%% file: main.tex
\documentclass{amsart}
\input{paperstyle}

\input{metadata}
\begin{document}
\begin{abstract}
We give a proof that seven equilateral triangles of side length one cannot cover a regular hexagon of side length greater than one, settling a conjecture of Karabash and Soifer.
\end{abstract}
\maketitle
\input{chapters/00-introduction}
\input{chapters/01-setup-and-corner-forms}

\input{chapters/02-inner-chains-and-global-minimum}

\input{chapters/03-boundary-gaps}
\input{chapters/04-forced-core}
\input{chapters/05-disk-envelope-and-contradiction}
\FloatBarrier
\input{chapters/06-remark}
\input{chapters/07-acknowledgements}

\input{chapters/references}
\end{document}

%% file: paperstyle.tex
\usepackage{amssymb,mathtools}
\usepackage{microtype}
\usepackage{xcolor,graphicx,tikz}
\usetikzlibrary{calc,arrows.meta,intersections}
\usepackage{booktabs,array,enumitem,flafter}
\usepackage[section]{placeins}
\usepackage[hidelinks]{hyperref}
\hypersetup{bookmarksnumbered=true,pdfstartview=FitH}
\theoremstyle{plain}
\newtheorem{theorem}{Theorem}[section]
\newtheorem{lemma}[theorem]{Lemma}
\newtheorem{proposition}[theorem]{Proposition}
\newtheorem{corollary}[theorem]{Corollary}
\newtheorem*{maintheorem}{Main theorem}
\theoremstyle{definition}
\newtheorem{definition}{Definition}[section]
\theoremstyle{remark}

\allowdisplaybreaks[1]

\definecolor{ink}{gray}{0}
\definecolor{teal}{gray}{0}
\definecolor{orange}{gray}{.35}
\definecolor{guide}{gray}{.52}
\definecolor{lightguide}{gray}{.88}
\definecolor{tealfill}{gray}{.92}
\definecolor{orangefill}{gray}{.80}
\tikzset{every node/.style={font=\small,inner sep=2pt},
 boundary/.style={draw=ink,line width=.65pt},
 construction/.style={draw=guide,line width=.45pt},
 emphasis/.style={draw=teal,line width=1pt},
 point/.style={circle,fill=ink,inner sep=1.25pt},
 openpoint/.style={circle,draw=teal,fill=white,line width=.65pt,inner sep=1.7pt}}


%% file: metadata.tex
\title[On the hexagon conjecture of Karabash and Soifer]{On the hexagon conjecture of Karabash and Soifer}
\author{Jineon Baek}
\author{Jeewon Kim}
\date{25 November 2026}
\keywords{Equilateral triangle, regular hexagon, covering, discrete geometry}

%% file: chapters/00-introduction.tex
\section{Introduction}
\begin{definition}
Call an equilateral triangle of side length one a \emph{unit triangle}.
\end{definition}
Can seven unit triangles cover a regular hexagon of side $1+\varepsilon$ for some
$\varepsilon>0$,
if their positions and orientations are unrestricted, and the triangles may overlap with each other?
Karabash and Soifer posed this hexagon covering problem in \emph{On Covering of Trigons}~\cite{KS2005},
motivated by Conway and Soifer's work on covering an equilateral triangle of side length strictly larger than $n$ using unit triangles \cite{CS2005}.

In this paper, we give an answer to the question of Karabash and Soifer.
\begin{maintheorem}
\label{thm:main-origin}
Seven unit equilateral triangles cannot cover a closed regular hexagon of side length greater than one.
\end{maintheorem}
We will use the equivalent open-triangle formulation.
\begin{definition}
\label{def-hexagon}
Let $H$ be a closed regular hexagon of side length 1.
\end{definition}
\begin{theorem}\label{thm:main}
Seven open unit equilateral triangles cannot cover $H$.
\end{theorem}

The two formulations (Main theorem and Theorem~\ref{thm:main}) are equivalent by scaling and compactness.
Indeed, if seven closed unit triangles cover a regular hexagon
of side length $1+\varepsilon$, scaling the entire configuration
by $(1+\varepsilon)^{-1}$ and enlarging each triangle about its
center to an open unit triangle yields a covering of $H$.
Conversely, if seven open unit triangles cover $H$, then their union is an open
neighborhood of the hexagon. By compactness, this union also
contains a sufficiently small homothetic enlargement of the
hexagon.

\subsection{Proof outline}
The six vertices and the center of $H$ are pairwise at distance at least
one. Each open unit triangle can therefore contain only one of them.
Call the six triangles at the vertices the \emph{vertex triangles} and
the seventh the \emph{center triangle}. Section~\ref{sec:setup}
translates each vertex triangle into one of two normal forms while
retaining its coverage inside $H$. The total area of the seven triangles
is the area of $H$ plus one unit triangle. This bounds how much area
the vertex triangles can lose outside $H$.

Each vertex triangle covers an initial interval on each of the two edges
at its vertex. Let $\mu$ be the shortest of these twelve lengths.
Section~\ref{sec:chains} compares the intervals on the outer hexagon
with those on the concentric hexagon $\mu H$. It shows that at exactly
one vertex, which we label $V_0$, the two outer lengths sum to more
than one. Section~\ref{sec:gaps} then uses the area bound to force the center triangle to meet
every edge of $\mu H$. As its three side normals differ by
$120^\circ$, it contains three alternating vertices of $\mu H$.
We then use these vertices to exclude a gap in the
vertex triangles' coverage of the outer boundary.

The last two sections use this information on either side of the spoke
from the center to $V_0$. Section~\ref{sec:core} constructs points
$S,T$, one on each side, and proves that all six vertex triangles miss
both. To complete the cover, the center triangle would have to contain
$S,T$ and a segment $AB$ forced by Section~\ref{sec:gaps}. Section~\ref{sec:separation}
reduces the enclosure of $A,B,S,T$ to four possible base directions.
In each direction the four points require a side length greater than one.

%% file: chapters/01-setup-and-corner-forms.tex
\section{Setup and normalized corner forms}\label{sec:setup}

\begin{definition}[Hexagon and basic geometric notation]\label{def-hexagon-notation}
For the unit hexagon $H$ in Definition~\ref{def-hexagon}, denote its
center by $O=(0,0)$ and label its vertices
$$
V_i=(\cos(i\pi/3),\sin(i\pi/3)),\qquad i=0,\ldots,5.
$$
All vertex indices are taken modulo six. Write
$$
e_i=[V_i,V_{i+1}],\qquad r_i=[O,V_i],
\qquad \Delta_i=\operatorname{conv}(O,V_i,V_{i+1}).
$$
Here $[P,Q]$ is the closed segment with endpoints $P$ and $Q$,
$[P,Q):=[P,Q]\setminus\{Q\}$, and $\operatorname{conv}$ denotes
convex hull. Thus $e_i$ is an outer edge, $r_i$ a spoke, and $\Delta_i$ a radial sector.
For a set $S$ and $s\ge0$, put $sS=\{sP:P\in S\}$; thus
$sH$ and $se_i$ are dilations about $O$.
\end{definition}

Suppose seven open unit equilateral triangles cover $H$.
The seven points $O,V_0,\ldots,V_5$ are pairwise at distance at least
one, whereas two points of an open unit triangle have distance strictly
less than one. Each triangle contains at most one of the seven points,
and seven triangles must cover all seven. Each therefore contains exactly
one.

\begin{definition}[Vertex and center triangles]\label{def-covering-triangles}
In the hypothetical cover, denote the triangle containing $V_i$ by $U_i$,
a \emph{vertex triangle} or \emph{$V_i$-triangle}, and the one containing
$O$ by $U_C$, the \emph{center triangle} or \emph{$C$-triangle}.
A \emph{$V$-triangle} means any of $U_0,\ldots,U_5$.
Their closures are closed unit equilateral triangles.
\end{definition}

\subsection*{Corner coordinates and localization}

\begin{definition}[Corner charts and inward corners]\label{def-corner-charts}
At $V_0$, set
$$
\mathbf u=V_5-V_0,\qquad \mathbf v=V_1-V_0,\qquad
P=(x,y)_0:=V_0+x\mathbf u+y\mathbf v.
$$
The unit basis vectors meet at $120^\circ$. In this chart,
$$
V_0=(0,0)_0,\quad V_5=(1,0)_0,\quad
V_1=(0,1)_0,\quad O=(1,1)_0,
$$
and
$$
H=\{(x,y)_0:0\le x,y\le2,\ |x-y|\le1\}.
$$
Define the \emph{inward corner} and its two boundary rays by
$$
W_0=\{(x,y)_0:x,y\ge0\},\qquad
R_A=\{(t,0)_0:t\ge0\},\qquad
R_B=\{(0,t)_0:t\ge0\}.
$$
At every other vertex, use the rotated chart
$$
(x,y)_i:=V_i+x\mathbf u_i+y\mathbf v_i,\qquad
\mathbf u_i=V_{i-1}-V_i,\quad \mathbf v_i=V_{i+1}-V_i,
$$
and define $W_i=\{(x,y)_i:x,y\ge0\}$.
\end{definition}
The same description of $H$ holds in every rotated corner chart.
We work at $V_0$ in local proofs and retain indices when comparing
triangles at different corners. In any chart, the metric and the change
to the next chart are
$$
|(x,y)_i-V_i|^2=x^2-xy+y^2,\qquad
(x,y)_i=(1+x-y,x)_{i+1}.
$$

We will repeatedly use a strict localization fact. Suppose $T$ is a
closed unit equilateral triangle and $V_i$ lies in its interior or in
the relative interior of one of its sides. Then
\begin{equation}\label{eq-contact-distance}
|P-V_i|<1\qquad(P\in T).
\end{equation}
Indeed, the closed unit disk centered at any vertex $Q$ of $T$
contains $T$. Its strict convexity puts every nonvertex point of
$T$, including $V_i$, in the open disk, so $|V_i-Q|<1$.
Thus the open unit disk centered at $V_i$ contains all three vertices
of $T$; by convexity it contains all of $T$.
For $x,y\ge0$,
$$
(x-y)^2\le x^2-xy+y^2,\qquad
(x+y)^2\le4(x^2-xy+y^2).
$$
Hence a point of $W_i$ less than one from $V_i$ has
$|x-y|<1$ and $x+y<2$, and belongs to $H$. Consequently
$$
T\cap W_i=T\cap H.
$$
This lets us compute coverage and area loss using only the inward corner.

 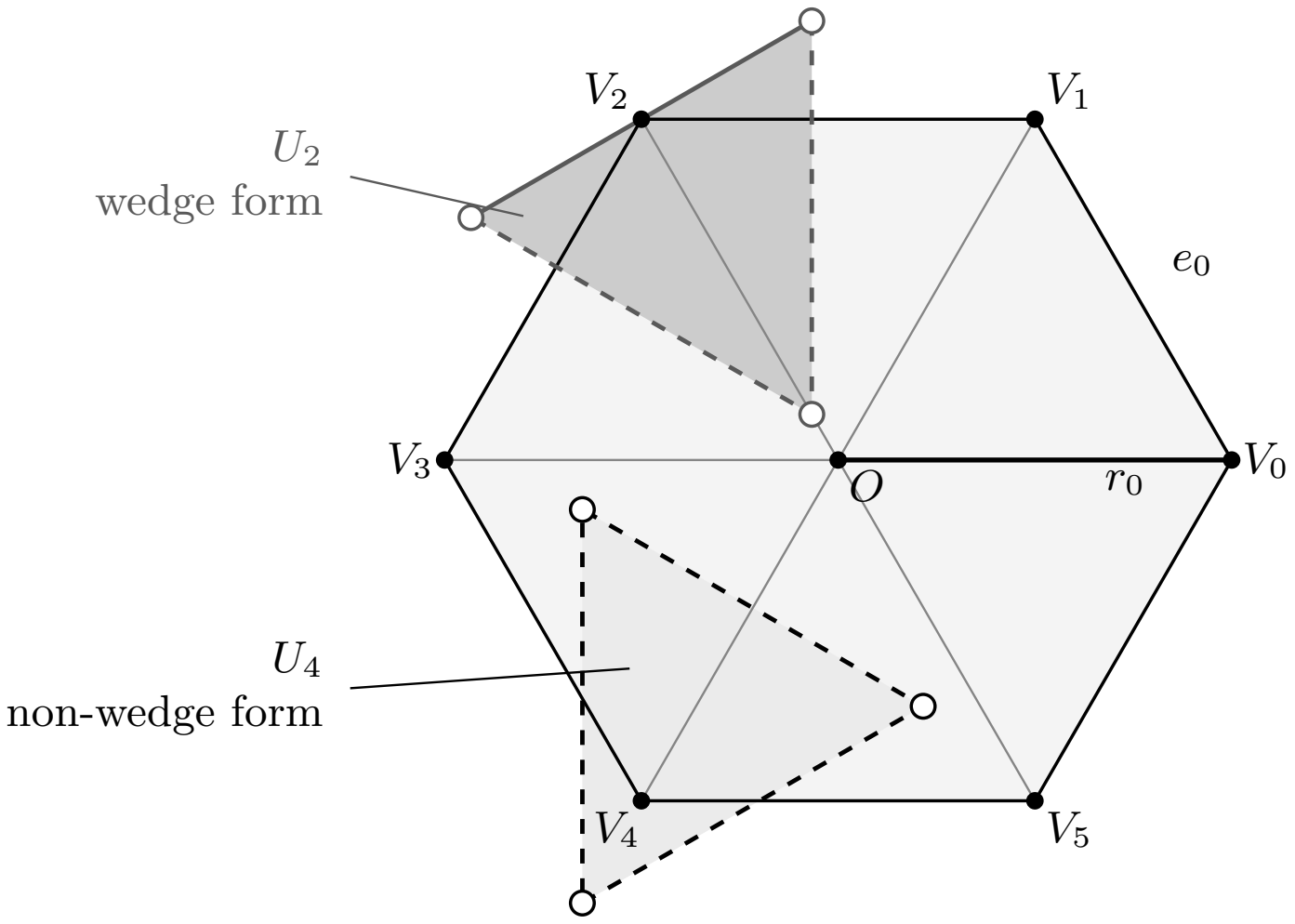
\begin{figure}
 \input{figures/hexagon-geometry.tex}%
 \caption{The spokes divide the unit hexagon $H$ into six unit equilateral triangles. Two normalized $V$-triangles illustrate the forms: $U_2$ has wedge form, with $V_2$ on its contact side, and $U_4$ has non-wedge form, with $V_4$ in its interior and exactly two triangle vertices in $H$. In both examples, dashed sides and all vertices are excluded; the relative interior of the solid contact side is included. The seven distinguished points $O,V_0,\ldots,V_5$ are mutually at distance at least one.}\label{fig:geometry}
 \end{figure}

\subsection*{Normalization by translation}

Here the vertices and sides of a triangle refer to its closure, and
membership in $H$ includes its boundary.
\begin{definition}[Wedge triangle]\label{def-wedge-triangle}
Let $T$ be a closed unit equilateral triangle with a side $S$.
The set $U=\operatorname{int}(T)\cup\operatorname{relint}(S)$
is a \emph{wedge triangle at $V_i$} if $V_i$ lies in the relative
interior of $S$, and the closed half-plane bounded by the line
through $S$ and containing $T$ also contains the inward corner
$W_i$. The side $S$ is the \emph{contact side}. A wedge triangle
is \emph{parallel} if its contact line contains an incident hexagon
edge, and \emph{tilted} otherwise.
\end{definition}

\begin{definition}[Non-wedge triangle]\label{def-nonwedge-triangle}
A \emph{non-wedge triangle at $V_i$} is an open unit
equilateral triangle $U$ containing $V_i$ in its interior
and having exactly two vertices of its closure in $H$.
All sides and vertices of a non-wedge triangle are excluded.
\end{definition}

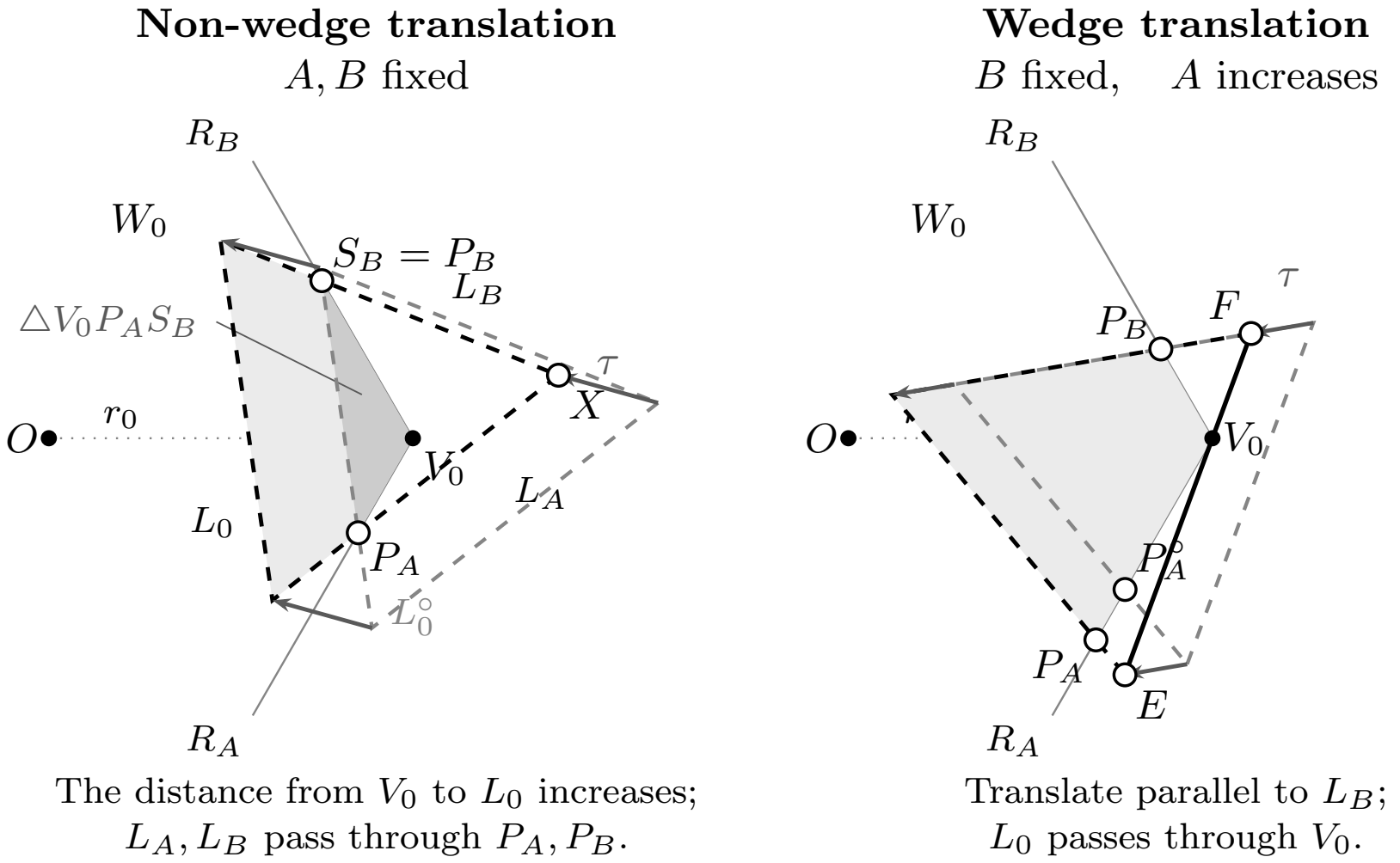
\begin{figure}
 \input{figures/normalization-translations.tex}%
 \caption{The two coverage-preserving translations at $V_0$. Light dashed outlines show the original triangle, dark outlines and light shading show the translated triangle and its covered region, and gray arrows show the common displacement. Left: $L_A^\circ,L_B^\circ$ translate to $L_A,L_B$ through the original exits $P_A,P_B$, while $L_0^\circ$ moves outward to $L_0$. The darker shaded corner triangle is cut off by the original $L_0^\circ$; here $S_B=P_B$. The new $L_A$ touches it only at the already excluded point $P_A$. Right: $L_B=L_B^\circ$ stays fixed, the new $L_0$ passes through $V_0$, and the remaining half-plane expands. Superscript $\circ$ marks an original side or exit. Dashed sides are excluded; only the relative interior of the solid contact side is included.}\label{fig:normalization-translations}
 \end{figure}

\begin{definition}[Normalized vertex triangles]\label{def-normalized-triangles}
A \emph{normalized $V_i$-triangle} has one of the preceding two forms.
Its included boundary consists of the relative interior of the contact
side in wedge form and is empty in non-wedge form.
\end{definition}
If exactly two vertices of $\overline U$ already lie in $H$, the open
triangle $U$ containing $V_i$ has non-wedge form. We may then take
the zero translation in the following lemma. Figure~\ref{fig:normalization-translations}
illustrates the general construction.

\begin{lemma}[Reduction to wedge and non-wedge forms]\label{lem-two-types}
Let $U$ be an open unit equilateral triangle containing $V_i$.
A translate of its closure, with the boundary convention above, gives
a triangle $\widetilde U$ in wedge or non-wedge form such that
$$
U\cap H\subseteq\widetilde U\cap H.
$$
\end{lemma}
\begin{proof}
Work at $V_0=0$, and write $W=\{xu+yv:x,y\ge0\}$, where $u,v$
are the two incident unit edge directions. Let $n_0,n_1,n_2$
be the outward unit normals of $U$, so that
$$
U=\{z:n_j\cdot z<c_j,\ j=0,1,2\},\qquad c_j>0.
$$
Translation by a vector $t$ adds $n_j\cdot t$ to each offset.
Conversely, any three changes with sum zero arise in this way.
Indeed, the first two determine $t$ since $n_0,n_1$ are independent,
and $n_0+n_1+n_2=0$ gives the third.

\emph{Wedge case.}
Suppose some normal, say $n_0$, has
$n_0\cdot u\le0$ and $n_0\cdot v\le0$.
Replace $(c_0,c_1,c_2)$ by $(0,c_1,c_2+c_0)$, and include the
relative interior of the new side $n_0\cdot z=0$.
On $W$ the first inequality is automatic, the second is unchanged,
and the third is relaxed. Thus $U\cap W$ is still covered.
The origin lies in the relative interior of the new contact side,
whose half-plane contains $W$, giving wedge form.

\emph{Non-wedge case.}
Otherwise, after relabeling the normals, their signs satisfy
$$
\begin{array}{c|cc}
&\cdot u&\cdot v\\ \hline
n_0&>0&>0\\
n_1&>0&\le0\\
n_2&\le0&>0.
\end{array}
$$
Indeed, for each of $u,v$, either one or two normals have positive
dot product. The rotation taking $u$ to $v$ cyclically permutes the three normals,
so the two positive-index sets are cyclic shifts of one another.
Two singletons would leave a normal nonpositive on both rays.
Thus the sets each have size two and share exactly one index.

Let $A,B>0$ be the first exit distances of $U$ along $u,v$.
Put $a=A(n_1\cdot u)\le c_1$ and $b=B(n_2\cdot v)\le c_2$.
Translate the triangle by replacing its offsets with
$$
(c'_0,c'_1,c'_2)
=\bigl(c_0+(c_1-a)+(c_2-b),\,a,\,b\bigr).
$$
The side $0$ inequality is relaxed. To check side $1$, if
$a=c_1$ nothing changes. Otherwise, $Au$ lies on the original
side $0$ (side $2$ cannot bound the $u$-ray), so
$c_0=A(n_0\cdot u)$. For $z=xu+yv\in U\cap W$, we have $x<A$,
and therefore
$$
n_1\cdot z=x(n_1\cdot u)+y(n_1\cdot v)
\le x(n_1\cdot u)<a.
$$
The symmetric argument gives $n_2\cdot z<b$. Thus
$U\cap W\subseteq\widetilde U\cap W$.

It remains to locate the three new vertices. At the intersection $X$
of sides $1$ and $2$ we have $n_0\cdot X=-a-b<0$, so $X\notin W$.
Side $1$ contains $Au$, a limit of covered points on the $u$-ray.
Its line meets $W$ in a ray starting at $Au$. Indeed,
$n_1\cdot(xu+yv)=a$ gives
$x=A-y(n_1\cdot v)/(n_1\cdot u)\ge A$ whenever $y\ge0$.
Since one endpoint $X$ lies outside this ray, the other lies on it.
The same argument on side $2$, with $Bv$ in place of $Au$, puts its
other endpoint in $W$. All three new offsets are positive, so $V_0$
remains interior. By \eqref{eq-contact-distance} and the resulting
localization to $W$, exactly the latter two vertices lie in $H$.

In both cases $H\subset W$ gives the required inclusion.
\end{proof}

Apply Lemma~\ref{lem-two-types} independently to the six vertex
triangles, leaving $U_C$ unchanged. We henceforth write $U_i$ for the normalized
triangles. Their assigned vertices remain nonvertex points of their
closures, so the contact-distance bound~\eqref{eq-contact-distance}
continues to apply.

\subsection*{Reaches and boundary conventions}

\begin{definition}[Boundary reaches and exit points]\label{def-boundary-reaches}
The \emph{boundary reaches} $A_i,B_i$ of $U_i$ are measured
from $V_i$ along its two incident edges, toward $V_{i-1}$ and
$V_{i+1}$, respectively. The corresponding \emph{exit points} are
\[
P_A=V_i+A_i(V_{i-1}-V_i),\qquad P_B=V_i+B_i(V_{i+1}-V_i).
\]
In distance from $V_i$, the covered intervals are $[0,A_i)$ and $[0,B_i)$.
\end{definition}
Both reaches lie in $(0,1)$. The strict side inequalities leave
a positive initial interval on each ray, and
the contact-distance bound~\eqref{eq-contact-distance}
makes each terminal distance less than one.
The terminal points belong to the closure but are excluded from the
covering triangle by strict side inequalities, including at the
parallel wedge orientations.
For a wedge triangle, the contact half-plane contains $H\subset W_i$,
so membership in $U_i\cap H$ is determined by the two open half-planes
bounded by its other sides. Consequently $U_i\cap K$ is relatively
open in every $K\subseteq H$. This also holds for non-wedge triangles,
which are open.

Areas are unchanged on taking closures, and for a closed set $K$,
$$
U_i\subseteq K\quad\Longleftrightarrow\quad\overline{U_i}\subseteq K.
$$
Coverage and point membership always use $U_i$ with its prescribed
boundary points.

\subsection*{Area budget and normal-form formulas}

\begin{definition}[Normalized area and area loss]\label{def-area-loss}
Put $h=\sqrt3/2$. Throughout,
$\operatorname{area}(S)$ means Euclidean area divided by $h/2$,
so a unit triangle has area one and $H$ has area six.
For a covering triangle $U$, define its \emph{area loss} by
$$
w(U)=\operatorname{area}(U\setminus H)
    =1-\operatorname{area}(U\cap H).
$$
\end{definition}
Because the seven normalized triangles still cover $H$,
$$
\begin{aligned}
6=\operatorname{area}(H)
&\le\operatorname{area}(U_C\cap H)
    +\sum_{i=0}^5\operatorname{area}(U_i\cap H)\\
&=7-w(U_C)-\sum_{i=0}^5w(U_i).
\end{aligned}
$$
The inequality allows points of $H$ to be covered more than once.
Rearranging gives
\begin{equation}\label{eq-area-budget}
w(U_C)+\sum_{i=0}^5 w(U_i)\le1.
\end{equation}
Thus the total area loss, summed over the seven triangles, is at most
the area of one unit triangle. We now calculate the losses of the
normalized vertex triangles.

\begin{definition}[Orientation parameters]\label{def-orientation-parameters}
For a normalized non-wedge $V_i$-triangle, let $L_0$ be the
line through the two vertices of its closure in $H$. Write
$L_0:x+p_i y=\gamma_i$ in chart $i$, with $p_i,\gamma_i>0$.
The number $p_i$ is its \emph{orientation parameter}.
For a normalized wedge triangle, the \emph{orientation parameter}
$k_i\in[0,1]$ describes its contact line as
$L_0:k_i x+(1-k_i)y=0$.
In the respective cases put
$$
D_i=
\begin{cases}
\sqrt{1+p_i+p_i^2},&\text{non-wedge},\\
\sqrt{1-k_i+k_i^2},&\text{wedge}.
\end{cases}
$$
When treating a single triangle, we abbreviate its parameters
and reaches by $p$ or $k$, $D$, $A$, and $B$.
\end{definition}

\begin{lemma}[Non-wedge side equations]\label{lem-nonwedge-sides}
Fix a normalized non-wedge triangle $U_i$, with edge reaches
$A=A_i>0$ and $B=B_i>0$, and use its orientation parameter
$p=p_i$ and $D=D_i=\sqrt{1+p+p^2}$.
The side joining its two vertices in $H$ lies on
$L_0:x+py=\gamma$, where $\gamma=\gamma_i>0$ in chart $i$;
the direction vector of $L_0$ is $p\mathbf u_i-\mathbf v_i$,
with corner-coordinate slope $-1/p$. Then
\begin{equation}\label{eq-Pform}
U_i=\left\{(x,y)_i:
\begin{aligned}
px-(1+p)y&<pA,\\
y-(1+p)x&<B,\\
x+py&<D-pA-B
\end{aligned}
\right\},
\end{equation}
where
\begin{equation}\label{eq-Pfeas}
D-pA-B\ge\max(A,pB).
\end{equation}
The feasibility condition means that the third side does not cut
either incident ray before its prescribed exit $(A,0)_i$ or
$(0,B)_i$. Equality is allowed: an exit can be a triangle vertex,
but it remains excluded from $U_i$.
\end{lemma}
\begin{proof}
Rotate the chosen corner to $V_0$ and omit its chart subscript.
The $120^\circ$ rotation sending $\mathbf u$ to $\mathbf v$
sends $\mathbf v$ to $-\mathbf u-\mathbf v$, so its coordinate
rule is $R(x,y)=(-y,x-y)$.

No side line can miss both $R_A$ and $R_B$: such a line is disjoint
from $W_0$, placing both endpoints of its side outside $H$, contrary
to the non-wedge definition. The side-line classification in
Lemma~\ref{lem-two-types} therefore gives a unique line $L_0$ meeting
$R_A$ and $R_B$, with $L_A$ meeting $R_A$ but not $R_B$,
and $L_B$ meeting $R_B$ but not $R_A$.
The separation argument in that proof puts $X=L_A\cap L_B$ outside
$W_0$, so the side on $L_0$ joins the two triangle vertices in $H$.
By convexity this side lies in $W_0$. Its relative interior meets
neither $R_A$ nor $R_B$: otherwise the whole side would lie on that
ray, forcing $V_0\in L_0$, contrary to $V_0$ being interior to the
triangle. Consequently the first exits satisfy $P_A\in L_A$ and
$P_B\in L_B$, possibly at endpoints of the side on $L_0$.
This argument also applies when no normalizing translation was needed.

The side line $L_0$ meets both $R_A$ and $R_B$, so write it as
$x+py=\gamma$, with $p,\gamma>0$.
Its direction vector $d=(p,-1)$ rotates to $(1,p+1)$, parallel
to $L_B$, and then to $(-p-1,-p)$, parallel to $L_A$.
The side lines through $P_A=(A,0)$
and $P_B=(0,B)$ are therefore
$$
L_A:\ px-(1+p)y=pA,\qquad
L_B:\ y-(1+p)x=B.
$$
Write $F_A=px-(1+p)y$, $F_B=y-(1+p)x$, and
$F_0=x+py$; these three expressions sum to zero.

The cosine rule gives the length of $d=p\mathbf u-\mathbf v$:
$$
|d|^2=p^2+1-2p\cos120^\circ=1+p+p^2=D^2.
$$
Thus a unit step $d/D$ along $L_0$ increases $F_A$ by
$F_A(d/D)=D$. At the two endpoints of this side, $F_A$ takes
the values $pA$ and $-B-\gamma$; the latter follows from
$F_B=B$, $F_0=\gamma$, and $F_A+F_B+F_0=0$.
Since the side has length one,
$$
pA+B+\gamma=D.
$$
This gives $\gamma=D-pA-B$ and proves \eqref{eq-Pform}.
The exit points belong to the closure, so
$\gamma\ge F_0(P_A)=A$ and $\gamma\ge F_0(P_B)=pB$, proving
\eqref{eq-Pfeas}.
\end{proof}

\begin{figure}
 \input{figures/corner-area-loss.tex}%
 \caption{Orientation and exterior area loss after normalization. The corner rays have unit directions $\mathbf u_0,\mathbf v_0$ meeting at $120^\circ$. In (a), $p=3/5$ determines the line $L_0$ joining the two triangle vertices in $H$; in (b), $k=1/2$ determines the contact line $L_0$ through $V_0$. The displayed direction vectors use this corner basis. The exterior pieces have darker shading; normalized area is an absolute determinant. In (a), $X=(x_X,y_X)_0$ has $x_X,y_X<0$, and the pieces $\triangle V_0P_AX$, $\triangle V_0XP_B$ have areas $-Ay_X$, $-Bx_X$. In (b), the two tips have the displayed areas; one vanishes at a parallel orientation. Localization identifies loss outside the inward corner with loss outside $H$. Dashed sides and open-circle endpoints are excluded.}\label{fig:corner-area-loss}
 \end{figure}
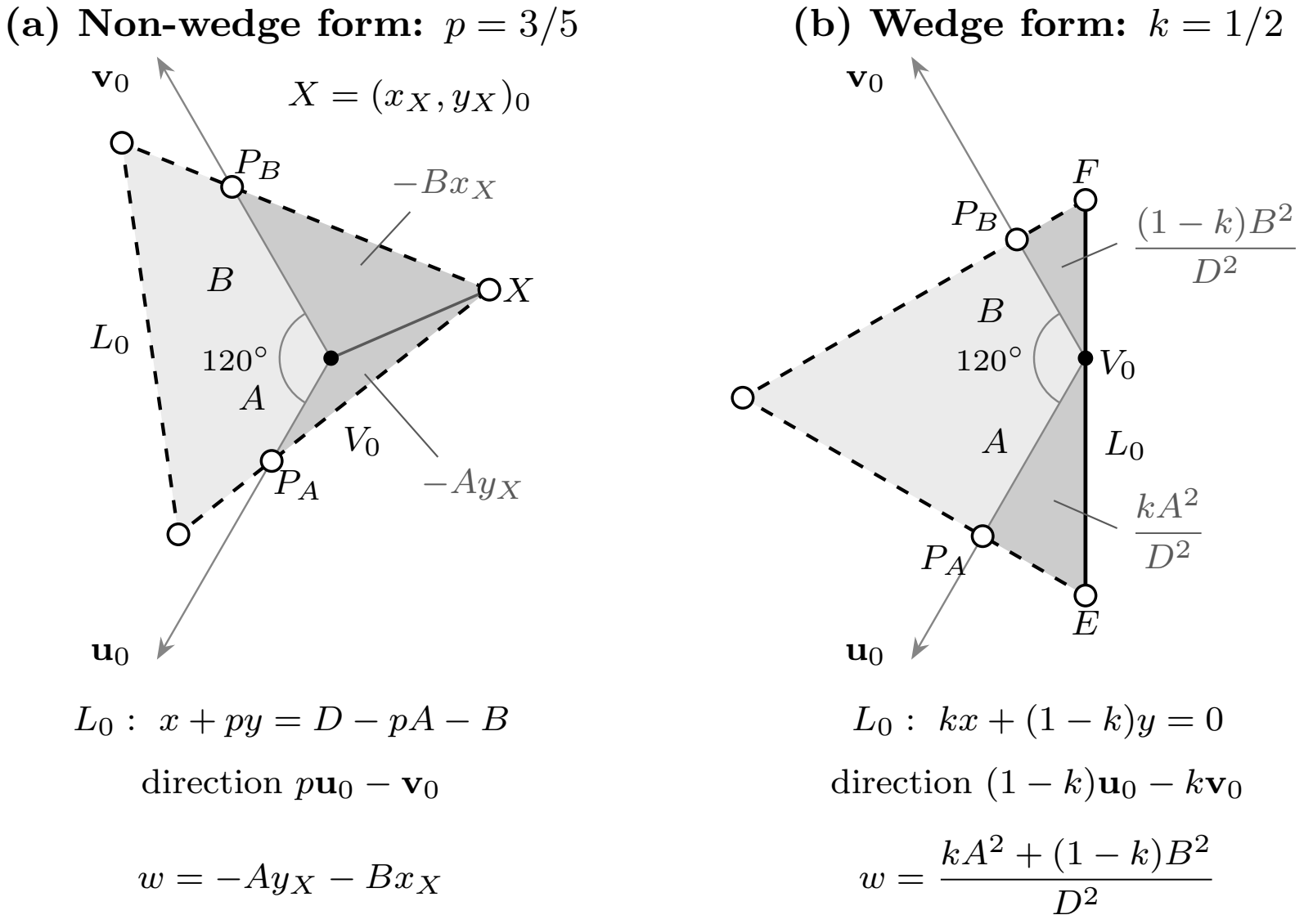

\begin{lemma}[Non-wedge area loss]\label{lem-nonwedge-quantities}
Under the hypotheses and notation of Lemma~\ref{lem-nonwedge-sides},
the normalized area loss $w=w(U_i)$ satisfies
\begin{equation}\label{eq-Pquant}
D^2w=p^2A^2+p(A+B)^2+B^2.
\end{equation}
\end{lemma}
\begin{proof}
Work in the $V_0$ chart. The localization consequence of the
contact-distance bound~\eqref{eq-contact-distance} identifies the
part outside $H$ with the part outside the inward corner $W_0$. For coordinate pairs
$P,Q,R$, normalized area is an absolute determinant:
$$
\operatorname{area}(\triangle PQR)
=\left|\det(Q-P,R-P)\right|.
$$
Indeed, the basis determinant has absolute value $h=\sqrt3/2$,
so ordinary area is $(h/2)|\det(Q-P,R-P)|$.
Put $V=V_0=(0,0)$, $P_A=(A,0)$, and $P_B=(0,B)$.

In non-wedge form, let $X$ be the intersection of
$px-(1+p)y=pA$ and $y-(1+p)x=B$. Its coordinates are
$$
x_X=-\frac{pA+(1+p)B}{D^2},\qquad
y_X=-\frac{p((1+p)A+B)}{D^2}.
$$
Both are negative. Up to boundary segments, the two exterior pieces in
Figure~\ref{fig:corner-area-loss}(a) are
$\triangle VP_AX$ and $\triangle VXP_B$.
Their normalized areas are $-Ay_X$ and $-Bx_X$, so
$$
w=-Ay_X-Bx_X
=\frac{p^2A^2+p(A+B)^2+B^2}{D^2}.
$$
\end{proof}

\begin{lemma}[Wedge side equations]\label{lem-wedge-sides}
Fix a normalized wedge triangle $U_i$, with edge reaches
$A=A_i>0$ and $B=B_i>0$, and use its orientation parameter
$k=k_i$ and $D=D_i=\sqrt{1-k+k^2}$.
Its contact line is $L_0:kx+(1-k)y=0$ in chart $i$.
The direction vector of $L_0$ is
$(1-k)\mathbf u_i-k\mathbf v_i$, with corner-coordinate slope
$-k/(1-k)$ for $k<1$; at $k=0,1$ the contact lines are
$y=0$ and $x=0$, respectively. Then
\begin{equation}\label{eq-Qform}
U_i=\left\{(x,y)_i:
\begin{aligned}
x-ky&<A,\\
y-(1-k)x&<B,\\
-kx-(1-k)y&\le0
\end{aligned}
\right\},
\qquad A+B=D.
\end{equation}
\end{lemma}
\begin{proof}
Work in the $V_0$ chart. As in the non-wedge proof, the
$120^\circ$ rotation has coordinate rule $R(x,y)=(-y,x-y)$.

The contact line passes through $V_0$, and its inward half-plane
contains $W_0$. We can therefore write it as
$-kx-(1-k)y=0$, with $0\le k\le1$.
Its direction vector $d=(1-k,-k)$ rotates to $(k,1)$ and
$(-1,k-1)$. The side lines through the two exits are consequently
$$
L_A:\ x-ky=A,\qquad L_B:\ y-(1-k)x=B.
$$
Again denote the three left-hand sides by $F_A,F_B,F_0$, in this
order with the contact expression last; their sum is zero.
The cosine rule now gives
$$
|d|^2=(1-k)^2+k^2-2k(1-k)\cos120^\circ=1-k+k^2=D^2.
$$
A unit step $d/D$ along the contact side increases $F_A$ by
$D$. Its endpoint values are $A$ and $-B$, so the unit side
length gives $A+B=D$. This proves \eqref{eq-Qform}, also at
$k=0,1$.
\end{proof}

\begin{lemma}[Wedge area loss]\label{lem-wedge-quantities}
Under the hypotheses and notation of Lemma~\ref{lem-wedge-sides},
the normalized area loss $w=w(U_i)$ satisfies
\begin{equation}\label{eq-Qquant}
w=\frac{kA^2+(1-k)B^2}{D^2}.
\end{equation}
Moreover,
\begin{equation}\label{eq-Qsquare}
w=k(1-k)+\left(\frac BD-k\right)^2.
\end{equation}
\end{lemma}
\begin{proof}
Work at $V_0$ and write $V=(0,0)$,
$P_A=(A,0)$, and $P_B=(0,B)$.
The localization consequence of the contact-distance
bound~\eqref{eq-contact-distance} reduces the area outside $H$
to the area outside $W_0$, and normalized triangle area in this chart is
$\left|\det(Q-P,R-P)\right|$.

In wedge form, solving for the contact-side endpoints gives
$$
E=\left(\frac{(1-k)A}{D^2},-\frac{kA}{D^2}\right),\qquad
F=\left(-\frac{(1-k)B}{D^2},\frac{kB}{D^2}\right).
$$
The third vertex has positive coordinates
$(A+kB)/D^2$ and $(B+(1-k)A)/D^2$, so it lies in $W_0$.
Up to boundary segments, the lost region therefore consists of the two exterior tips in
Figure~\ref{fig:corner-area-loss}(b), with areas
$$
\operatorname{area}(\triangle VP_AE)=\frac{kA^2}{D^2},\qquad
\operatorname{area}(\triangle VP_BF)=\frac{(1-k)B^2}{D^2}.
$$
Their sum proves the wedge loss formula. At $k=0$ or $k=1$, one
tip has area zero. Finally, substitute $A=D-B$ from Lemma~\ref{lem-wedge-sides}
and complete the square to obtain \eqref{eq-Qsquare}.
\end{proof}

By the side equations of Lemma~\ref{lem-wedge-sides}, the
relative openness noted earlier can be written explicitly for a
wedge triangle:
\begin{equation}\label{eq-relative-open}
U_i\cap H=H\cap\{(x,y)_i:x-k_i y<A_i,\ y-(1-k_i)x<B_i\}.
\end{equation}
The contact inequality is automatic on $H$.

The wedge triangle is tilted for $0<k<1$, and parallel for $k=0,1$.
In the square identity~\eqref{eq-Qsquare} of
Lemma~\ref{lem-wedge-quantities}, $k(1-k)$ is the loss forced by orientation;
the square is the additional loss from placement along the contact side.

\begin{definition}[Deficit and supercriticality]\label{def-deficit}
For each normalized $V_i$-triangle, its \emph{deficit} is
$$
\delta_i=1-A_i-B_i.
$$
The sum $A_i+B_i$ is the total length it covers on its two incident
edges. The triangle is \emph{supercritical} when $\delta_i<0$,
equivalently when $A_i+B_i>1$.
\end{definition}

\begin{lemma}[Wedge deficit]\label{lem-contact-deficit}
For a wedge triangle, $A+B=D$, and its deficit satisfies
\begin{equation}\label{eq-contact-deficit}
\delta=1-D=\frac{k(1-k)}{1+D}\ge\frac12k(1-k),
\qquad D=\sqrt{1-k+k^2}\le1.
\end{equation}
The inequality is strict for $0<k<1$, and $\delta=0$ exactly at
$k=0,1$.
\end{lemma}
\begin{proof}
By Lemma~\ref{lem-wedge-sides}, $A+B=D$. Rationalize
$1-D$, noting that
$1-D^2=k(1-k)$. For $0<k<1$, the numerator is positive and $D<1$.
\end{proof}

By Lemma~\ref{lem-contact-deficit}, wedge triangles cannot be
supercritical, since $A_i+B_i=D\le1$.

We will use three consequences of the exact loss formulas: a bound
from the smaller reach, a wedge orientation bound, and a stronger
bound for supercritical triangles. The first supplies a common lower
bound for all six vertex-triangle losses in the area budget.

\begin{corollary}[Local area-loss bounds]\label{lem-area}
Every normalized $V$-triangle satisfies $w\ge\min(A,B)^2$.
A wedge triangle also satisfies
\begin{equation}\label{eq-Qloss}
w\ge k(1-k).
\end{equation}
A supercritical triangle has non-wedge form and satisfies
\begin{equation}\label{eq-super-loss}
w>\max(A,B)^2.
\end{equation}
\end{corollary}
\begin{proof}
In non-wedge form, Lemma~\ref{lem-nonwedge-quantities}
and \eqref{eq-Pquant} express $w$ as a weighted
average of $A^2,(A+B)^2,B^2$, with positive weights $p^2,p,1$.
Each square is at least $\min(A,B)^2$, so
$w\ge\min(A,B)^2$.
In wedge form, Lemma~\ref{lem-wedge-quantities} gives
$$
w=\frac{kA^2+(1-k)B^2}{D^2}
\ge\frac{\min(A,B)^2}{D^2}\ge\min(A,B)^2,
$$
since $D\le1$.
The orientation bound follows from the square identity
\eqref{eq-Qsquare} in Lemma~\ref{lem-wedge-quantities}.

For the supercritical bound, a supercritical triangle has non-wedge
form by Lemma~\ref{lem-contact-deficit}. Put $s=A+B>1$.
The feasibility condition~\eqref{eq-Pfeas} from
Lemma~\ref{lem-nonwedge-sides} gives
$pA+s\le D$ and $ps+B\le D$.
Using the loss formula~\eqref{eq-Pquant} from
Lemma~\ref{lem-nonwedge-quantities}, we express $w-A^2$ and
$w-B^2$ in terms
of these two bounded quantities:
$$
p(w-A^2)=s^2-\left(\frac{pA+s}{D}\right)^2,\qquad
\frac{w-B^2}{p}=s^2-\left(\frac{ps+B}{D}\right)^2.
$$
Each squared fraction is at most one, whereas $s^2>1$.
Since $p>0$, both $w-A^2$ and $w-B^2$ are positive.
\end{proof}

\subsection*{The global minimum and boundary coverage}

\begin{definition}[Global minimum reach]\label{def-minimum-reach}
The \emph{global minimum reach} and corresponding \emph{inner hexagon} are
$$
\mu=\min_{0\le i\le5}\min(A_i,B_i)>0,
\qquad \mu H=\{\mu P:P\in H\}.
$$
\end{definition}
Choosing an attained minimum gives both a lower bound for every reach
and an exact unit separation at a minimizing reach. Indeed, if
$B_i=\mu$, its boundary exit $Q=(1-\mu)V_i+\mu V_{i+1}$ satisfies
$$
Q-\mu V_{i+2}=V_i,\qquad |Q-\mu V_{i+2}|=1,
$$
because $V_{i+1}-V_i=V_{i+2}$. Lemma~\ref{lem-mingap} will use this
identity to exclude a gap endpoint (which will be defined later) at the minimum reach.
Since $A_i,B_i\ge\mu$, Corollary~\ref{lem-area} gives
$w(U_i)\ge\mu^2$ for each of the six vertex triangles.
Summing and applying the area-budget inequality
\eqref{eq-area-budget} gives
$$
6\mu^2\le\sum_{i=0}^5 w(U_i)\le1,\qquad
0<\mu\le\frac1{\sqrt6}<\frac12.
$$
By cyclic relabeling and, if necessary, reflecting the whole normalized
configuration, assume $B_5=\mu$.
This selects one minimizing reach; uniqueness will follow in
Section~\ref{sec:core}.
We keep these global labels and the same inner scale $\mu$ throughout,
with later relabelings confined to individual local arguments.

Reflection in the corner's angle bisector interchanges $x,y$ and $A,B$.
In non-wedge form it replaces $p$ by $1/p$ and $D$ by $D/p$.
In wedge form it replaces $k$ by $1-k$ and leaves $D$ unchanged.

\paragraph{Boundary and spoke localization}
If $P\in U_j$, the contact-distance bound
\eqref{eq-contact-distance} established above requires $|P-V_j|<1$. We exclude a
possible covering triangle by showing that its assigned vertex is at
least one unit from $P$. In this way we will show that, among
$V$-triangles, only $U_i,U_{i+1}$ can meet the relative interior of
$e_i$, and only $U_{i-1},U_i,U_{i+1}$ can meet $r_i\setminus\{O\}$.
For the edge assertion, rotate to $e_0$ and write
$P=(1-t)V_0+tV_1$, $0<t<1$. Its squared distances to
$V_5,V_2$ are
$1+t+t^2$ and $1+(1-t)+(1-t)^2$; those to $V_3,V_4$ are at least
three. For the spoke assertion, write $P=tV_i$, where $0<t\le1$
is its distance from $O$. If $j\notin\{i-1,i,i+1\}$, then
$$
|P-V_j|^2=1+t^2-2t\cos((j-i)\pi/3)\ge1+t+t^2>1.
$$
No normalized $V$-triangle contains another distinguished point.

\paragraph{Missing edges}
\begin{definition}[Missing edges and boundary gaps]\label{def-missing-edges}
An edge $e_i$ is \emph{missing} if its two endpoint triangles
$U_i,U_{i+1}$ do not cover it; otherwise it is \emph{nonmissing}.
The \emph{boundary gap} on a missing edge is the set of points
of $e_i$ covered by neither endpoint triangle.
\end{definition}
To describe the gap, parameterize
$$
P(t)=(1-t)V_i+tV_{i+1},\qquad 0\le t\le1.
$$
The triangle $U_i$ contains $P(t)$ exactly when $t<B_i$, while
$U_{i+1}$ contains it exactly when $t>1-A_{i+1}$. Thus $e_i$
is missing exactly when
\begin{equation}\label{eq-missing}
B_i+A_{i+1}\le1.
\end{equation}
In that case, the gap left by the two endpoint triangles is precisely
$$
\{P(t):B_i\le t\le1-A_{i+1}\}.
$$
It is a nontrivial closed interval when the inequality is strict and a
single point when equality holds. Its endpoints are included because
the two reach terminal points are excluded from their triangles.
Since $0<A_{i+1},B_i<1$, the gap lies in the relative interior of
$e_i$.

By the boundary localization established above, every other
$V$-triangle is excluded, so the assumed cover forces the entire gap into $U_C$.
A nonmissing edge has $B_i+A_{i+1}>1$ and is covered by its two
endpoint triangles.

The open $C$-triangle cannot meet two nonadjacent hexagon edges.
Up to symmetry, such a pair is either $e_0,e_2$ or $e_0,e_3$.
In the original Cartesian coordinates, every point of $e_0$ has
horizontal coordinate at least $1/2$, while every point of $e_2$
has horizontal coordinate at most $-1/2$. Thus any point of $e_0$
is at least one unit from any point of $e_2$. The opposite edges
$e_0,e_3$ lie on parallel lines at distance $\sqrt3$.
Both possibilities contradict the fact that two points of an open
unit triangle are less than one unit apart.
Since any three hexagon edges contain a nonadjacent pair, $U_C$
meets at most two edges; if it meets two, they are adjacent.
Every missing edge is met by $U_C$, so there are at most two
missing edges, and any two are adjacent.

%% file: figures/hexagon-geometry.tex
\begin{tikzpicture}[x=2.8cm,y=2.8cm,
 wedge/.style={draw=orange,line width=.9pt},
 nonwedge/.style={draw=teal,line width=.9pt,dashed},
 formleader/.style={line width=.45pt},
 formlabel/.style={align=right,anchor=east}]
 \coordinate (O) at (0,0);
 \foreach \i in {0,...,5}{\coordinate (V\i) at ({60*\i}:1);}
 \coordinate (WE) at ({-1/2-sqrt(3)/4},{sqrt(3)/2-1/4});
 \coordinate (WF) at ({-1/2+sqrt(3)/4},{sqrt(3)/2+1/4});
 \coordinate (WG) at ({-1/2+sqrt(3)/4},{sqrt(3)/2-3/4});
 \coordinate (NX) at (-13/20,{-13*sqrt(3)/20});
 \coordinate (NY) at ({sqrt(3)/2-13/20},{1/2-13*sqrt(3)/20});
 \coordinate (NZ) at (-13/20,{1-13*sqrt(3)/20});
 \fill[lightguide!35] (V0)--(V1)--(V2)--(V3)--(V4)--(V5)--cycle;
 \fill[orangefill] (WE)--(WF)--(WG)--cycle;
 \fill[tealfill] (NX)--(NY)--(NZ)--cycle;
 \foreach \i in {0,...,5}{\draw[construction] (O)--(V\i);}
 \draw[boundary] (V0)--(V1)--(V2)--(V3)--(V4)--(V5)--cycle;
 \draw[emphasis] (O)--(V0);
 \draw[wedge] (WE)--(WF);
 \draw[wedge,dashed] (WF)--(WG)--(WE);
 \draw[nonwedge] (NX)--(NY)--(NZ)--cycle;
 \foreach \P in {WE,WF,WG}{\node[openpoint,draw=orange] at (\P) {};}
 \foreach \P in {NX,NY,NZ}{\node[openpoint] at (\P) {};}
 \foreach \i in {0,...,5}{\node[point] at (V\i) {};}
 \foreach \i/\pos in {0/right,1/above right,2/above left,3/left,5/below right}{\node[\pos] at (V\i) {$V_\i$};}
 \node[below left,xshift=2pt] at (V4) {$V_4$};
 \node[point] at (O) {};\node[below right] at (O) {$O$};
 \node[below] at (.73,0) {$r_0$};
 \node[right] at (.82,.5) {$e_0$};
 \draw[formleader,orange] (-1.24,.72)--(-.80,.62);
 \node[formlabel,text=orange] at (-1.28,.72) {$U_2$\\wedge form};
 \draw[formleader,teal] (-1.24,-.58)--(-.53,-.53);
 \node[formlabel,text=teal] at (-1.28,-.58) {$U_4$\\non-wedge form};
\end{tikzpicture}

%% file: figures/normalization-translations.tex
\begin{tikzpicture}[x=2.8cm,y=2.8cm,
 original/.style={draw=guide,line width=.8pt,dashed},
 translated/.style={draw=teal,line width=.9pt,dashed},
 displacement/.style={draw=orange,line width=.9pt,-{Stealth[length=4pt]}},
 anglemark/.style={draw=ink,line width=.45pt},
 anglelabel/.style={font=\footnotesize,fill=white,inner sep=1pt,text=ink},
 leader/.style={draw=ink,line width=.35pt},
 raylabel/.style={font=\footnotesize,text=ink}]
\begin{scope}
\path[use as bounding box] (-.12,-1.18) rectangle (1.95,1.24);
\node[font=\small\bfseries,text=ink] at (.90,1.13)
 {Non-wedge translation};
\node at (.90,.99) {$A,B\text{ fixed}$};
\draw[construction] (.56,-.762102355)--(1,0)--(.56,.762102355);
\draw[construction,dotted] (0,0)--(1,0);
\node[raylabel,below left] at (.56,-.762102355) {$R_A$};
\node[raylabel,above left] at (.56,.762102355) {$R_B$};
\node[raylabel,above] at (.20,0) {$r_0$};
\node[text=ink] at (.25,.60) {$W_0$};

\begin{scope}
\clip (1,0)--(.5,.866025404)--(-.5,.866025404)
 --(-1,0)--(-.5,-.866025404)--(.5,-.866025404)--cycle;
\fill[tealfill] (1.400000000,0.173205081)
 --(0.614285714,-0.445384493)--(0.471428571,0.544358825)--cycle;
\end{scope}
\fill[orangefill] (1,0)--(0.850000000,-0.259807621)
 --(0.750000000,0.433012702)--cycle;
\draw[leader,orange] (.46,.32)--(.86,.12);
\node[font=\footnotesize,text=orange,anchor=east] at (.44,.32)
 {$\triangle V_0P_AS_B$};
\draw[original] (1.673469388,0.097206933)
 --(0.887755102,-0.521382641)--(0.744897959,0.468360678)--cycle;
\draw[translated] (1.400000000,0.173205081)
 --(0.614285714,-0.445384493)--(0.471428571,0.544358825)--cycle;
\draw[displacement] (1.673469388,0.097206933)--(1.400000000,0.173205081);
\draw[displacement] (0.887755102,-0.521382641)--(0.614285714,-0.445384493);
\draw[displacement] (0.744897959,0.468360678)--(0.471428571,0.544358825);
\node[text=orange,above] at (1.536734694,.15) {$\tau$};
\node[openpoint] at (1.400000000,0.173205081) {};
\node[below right] at (1.400000000,.158) {$X$};
\node[font=\footnotesize,text=teal,below right] at (1.25,-.08) {$L_A$};
\node[font=\footnotesize,text=teal,above] at (1.18,.34) {$L_B$};
\node[font=\footnotesize,text=teal,left] at (.54,-.23) {$L_0$};
\node[font=\footnotesize,text=guide,right] at (.91,-.49) {$L_0^\circ$};
\node[point] at (1,0) {};\node[below right] at (1,-.01) {$V_0$};
\node[point] at (0,0) {};\node[left] at (0,0) {$O$};
\node[openpoint] at (0.850000000,-0.259807621) {};
\node[below right] at (0.850000000,-0.259807621) {$P_A$};
\node[openpoint] at (0.750000000,0.433012702) {};
\node[above right] at (0.750000000,0.433012702) {$S_B=P_B$};
\node[font=\footnotesize,align=center] at (.90,-1.04)
 {The distance from $V_0$ to $L_0$ increases;\\$L_A,L_B$ pass through $P_A,P_B$.};
\end{scope}

\begin{scope}[xshift=6.15cm]
\path[use as bounding box] (-.12,-1.18) rectangle (1.95,1.24);
\node[font=\small\bfseries,text=ink] at (.90,1.13)
 {Wedge translation};
\node at (.90,.99) {$B\text{ fixed},\quad A\text{ increases}$};
\draw[construction] (.56,-.762102355)--(1,0)--(.56,.762102355);
\draw[construction,dotted] (0,0)--(1,0);
\node[raylabel,below left] at (.56,-.762102355) {$R_A$};
\node[raylabel,above left] at (.56,.762102355) {$R_B$};
\node[raylabel,above] at (.20,0) {$r_0$};
\node[text=ink] at (.25,.60) {$W_0$};

\begin{scope}
\clip (1,0)--(.5,.866025404)--(-.5,.866025404)
 --(-1,0)--(-.5,-.866025404)--(.5,-.866025404)--cycle;
\fill[tealfill] (0.759737213,-0.650230242)
 --(1.106336973,0.287782874)--(0.120693905,0.118940513)--cycle;
\end{scope}
\draw[original] (0.930549038,-0.620969881)
 --(1.277148798,0.317043235)--(0.291505730,0.148200874)--cycle;
\draw[emphasis] (0.759737213,-0.650230242)--(1.106336973,0.287782874);
\draw[translated] (1.106336973,0.287782874)
 --(0.120693905,0.118940513)--(0.759737213,-0.650230242);
\draw[displacement] (0.930549038,-0.620969881)--(0.759737213,-0.650230242);
\draw[displacement] (1.277148798,0.317043235)--(1.106336973,0.287782874);
\draw[displacement] (0.291505730,0.148200874)--(0.120693905,0.118940513);
\node[text=orange,above] at (1.210000000,.39) {$\tau$};
\node[openpoint] at (0.759737213,-0.650230242) {};
\node[below right] at (0.759737213,-0.665) {$E$};
\node[openpoint] at (1.106336973,0.287782874) {};
\node[above left] at (1.106336973,.30) {$F$};
\node[point] at (1,0) {};\node[right] at (1,0) {$V_0$};
\node[point] at (0,0) {};\node[left] at (0,0) {$O$};
\node[openpoint] at (0.760000000,-0.415692194) {};
\node[above right] at (0.760000000,-0.415692194) {$P_A^\circ$};
\node[openpoint] at (0.680000000,-0.554256258) {};
\node[below left] at (0.680000000,-0.554256258) {$P_A$};
\node[openpoint] at (0.858372444,0.245306122) {};
\node[above left] at (0.858372444,0.245306122) {$P_B$};
\node[font=\footnotesize,align=center] at (.90,-1.04)
 {Translate parallel to $L_B$;\\$L_0$ passes through $V_0$.};
\end{scope}
\end{tikzpicture}

%% file: figures/corner-area-loss.tex
\begin{tikzpicture}[x=3.2cm,y=3.2cm,
 closedside/.style={draw=teal,line width=.9pt},
 openside/.style={draw=teal,line width=.8pt,dashed},
 divider/.style={draw=orange,line width=.65pt},
 smalllabel/.style={font=\footnotesize,inner sep=1pt},
 leader/.style={draw=orange,line width=.4pt}]
\begin{scope}
\path[use as bounding box] (.15,-1.47) rectangle (1.74,.92);
\node[font=\small\bfseries,text=ink] at (.90,.84)
 {(a) Non-wedge form: $p=3/5$};
\fill[tealfill] (1.400000000,.173205081)
 --(.614285714,-.445384493)--(.471428571,.544358825)--cycle;
\fill[orangefill] (1.400000000,.173205081)
 --(.850000000,-.259807621)--(1,0)--cycle;
\fill[orangefill] (1.400000000,.173205081)
 --(1,0)--(.750000000,.433012702)--cycle;
\draw[construction,<->,>=Stealth] (.56,-.762102355)--(1,0)--(.56,.762102355);
\node[smalllabel,anchor=east,text=ink] at (.51,-.75) {$\mathbf u_0$};
\node[smalllabel,anchor=east,text=ink] at (.51,.70) {$\mathbf v_0$};
\draw[construction] (.935,.112583302)
 arc[start angle=120,end angle=240,radius=.13];
\node[font=\scriptsize,text=ink,inner sep=.4pt]
 at (.76,0) {$120^\circ$};
\draw[openside] (1.400000000,.173205081)
 --(.614285714,-.445384493)--(.471428571,.544358825)--cycle;
\path (.614285714,-.445384493)--(.471428571,.544358825)
 node[midway,left=3pt,smalllabel,text=teal] {$L_0$};
\draw[divider] (1,0)--(1.400000000,.173205081);
\node[point] at (1,0) {};
\node[smalllabel,below] at (1.08,-.16) {$V_0$};
\node[openpoint] at (1.400000000,.173205081) {};
\node[smalllabel,right] at (1.420000000,.173205081) {$X$};
\node[openpoint] at (.850000000,-.259807621) {};
\node[smalllabel,below right] at (.84,-.27) {$P_A$};
\node[openpoint] at (.750000000,.433012702) {};
\node[smalllabel,above right] at (.74,.44) {$P_B$};
\node[openpoint] at (.614285714,-.445384493) {};
\node[openpoint] at (.471428571,.544358825) {};
\node[smalllabel] at (.80,-.10) {$A$};
\node[smalllabel] at (.72,.20) {$B$};
\node[smalllabel] at (1.20,.66) {$X=(x_X,y_X)_0$};
\draw[leader] (1.085,-.04)--(1.27,-.25);
\node[smalllabel,text=orange] at (1.36,-.32) {$-A y_X$};
\draw[leader] (1.075,.235)--(1.20,.37);
\node[smalllabel,text=orange] at (1.29,.44) {$-B x_X$};
\node[font=\footnotesize,align=center,anchor=base] at (.90,-.94)
 {$L_0:\ x+py=D-pA-B$};
\node[font=\footnotesize,align=center,anchor=base,text=teal] at (.90,-1.10)
 {direction $p\mathbf u_0-\mathbf v_0$};
\node[font=\footnotesize,align=center,anchor=base] at (.90,-1.34)
 {$w=-A y_X-B x_X$};
\end{scope}

\begin{scope}[xshift=6.1cm]
\path[use as bounding box] (.10,-1.47) rectangle (1.76,.92);
\node[font=\small\bfseries,text=ink] at (.88,.84)
 {(b) Wedge form: $k=1/2$};
\fill[tealfill] (1,-.6)--(1,.4)--(.133974596,-.1)--cycle;
\fill[orangefill] (1,0)--(.740192379,-.45)--(1,-.6)--cycle;
\fill[orangefill] (1,0)--(.826794919,.3)--(1,.4)--cycle;
\draw[construction,<->,>=Stealth] (.56,-.762102355)--(1,0)--(.56,.762102355);
\node[smalllabel,anchor=east,text=ink] at (.51,-.75) {$\mathbf u_0$};
\node[smalllabel,anchor=east,text=ink] at (.51,.70) {$\mathbf v_0$};
\draw[construction] (.935,.112583302)
 arc[start angle=120,end angle=240,radius=.13];
\node[font=\scriptsize,text=ink,inner sep=.4pt]
 at (.76,0) {$120^\circ$};
\draw[openside] (1,.4)--(.133974596,-.1)--(1,-.6);
\draw[closedside] (1,-.6)--(1,.4);
\path (1,-.6)--(1,.4)
 node[pos=.38,right=3pt,smalllabel,text=teal] {$L_0$};
\draw[leader] (.92,-.36)--(1.08,-.43);
\draw[leader] (.94,.23)--(1.08,.29);
\node[smalllabel,anchor=west,text=orange] at (1.10,-.43) {$\dfrac{kA^2}{D^2}$};
\node[smalllabel,anchor=west,text=orange] at (1.10,.29) {$\dfrac{(1-k)B^2}{D^2}$};
\node[point] at (1,0) {};
\node[smalllabel,right] at (1.02,-.015) {$V_0$};
\node[openpoint] at (1,-.6) {};
\node[smalllabel,below] at (1,-.625) {$E$};
\node[openpoint] at (1,.4) {};
\node[smalllabel,above] at (1,.43) {$F$};
\node[openpoint] at (.133974596,-.1) {};
\node[openpoint] at (.740192379,-.45) {};
\node[smalllabel,below left] at (.72,-.46) {$P_A$};
\node[openpoint] at (.826794919,.3) {};
\node[smalllabel,above left] at (.80,.31) {$P_B$};
\node[smalllabel] at (.77,-.21) {$A$};
\node[smalllabel] at (.76,.12) {$B$};
\node[font=\footnotesize,align=center,anchor=base] at (.88,-.94)
 {$L_0:\ kx+(1-k)y=0$};
\node[font=\footnotesize,align=center,anchor=base,text=teal] at (.88,-1.10)
 {direction $(1-k)\mathbf u_0-k\mathbf v_0$};
\node[font=\footnotesize,align=center,anchor=base] at (.88,-1.34)
 {$w=\dfrac{kA^2+(1-k)B^2}{D^2}$};
\end{scope}
\end{tikzpicture}

%% file: chapters/02-inner-chains-and-global-minimum.tex
\section{Inner chains and the global minimum}\label{sec:chains}

A vertex triangle can reach only the two inner sectors adjacent to its
own spoke. We begin by excluding the neighboring spokes.

\begin{lemma}[Neighboring-spoke exclusion]\label{lem-inner}
Every normalized vertex triangle $U_i$ misses both $[O,\mu V_{i-1}]$
and $[O,\mu V_{i+1}]$.
\end{lemma}
\begin{proof}
By reflection it suffices to consider $Q=tV_{i+1}$, where
$0\le t\le\mu$. In chart $i$ we have $Q=(1-t,1)_i$ and $A,B\ge t$.

If $U_i$ is a non-wedge and contains $Q$, its third side inequality
in \eqref{eq-Pform} gives $1-t+p<D-pA-B$. But $D<1+p$ and $B\ge t$,
so $D-pA-B<1+p-t$.

If $U_i$ is a wedge and contains $Q$, its two strict side inequalities
in \eqref{eq-Qform} give
\[
 A>1-k-t,\qquad B>k+(1-k)t.
\]
Since $A\ge t$, the first gives $2A>1-k$. Multiplying it by $1-k$
and adding the second eliminates $t$ and yields
$(1-k)A+B>(1-k)^2+k=D^2$. Therefore
\[
 D=A+B=kA+\bigl((1-k)A+B\bigr)
   >\tfrac12 k(1-k)+D^2=\tfrac12(1+D^2)\ge D.
\]
Both cases exclude $Q$.
\end{proof}

\begin{figure}
 \input{figures/inner-sector-localization.tex}%
 \caption{The neighboring spokes at $\mu=3/10$. Left, the two darker shaded sectors contain $U_0\cap\mu H$. Right, an enlarged view shows why $U_0$ misses the lightly shaded region $K$. For $X\in K$, the segment $V_0X$ crosses the excluded spoke $[O,\mu V_1]$ at $Y$. Convexity rules out $X\in U_0$.}\label{fig:inner-localization}
 \end{figure}
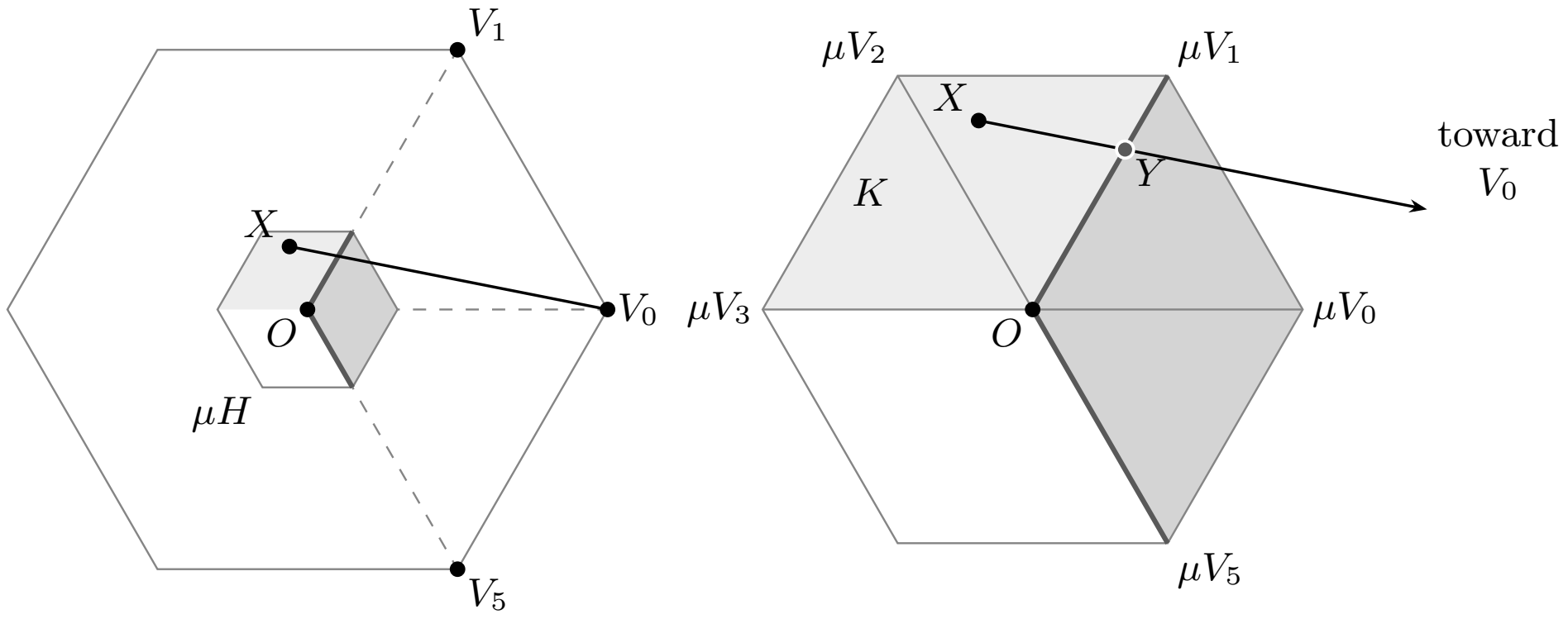

\begin{corollary}[Inner sector localization and forced edge coverage]\label{cor-innerlocal}
Every $V$-triangle satisfies
$$
U_i\cap \mu H\subseteq\operatorname{conv}(O,\mu V_{i-1},\mu V_i)
\cup\operatorname{conv}(O,\mu V_i,\mu V_{i+1}).
$$
If $U_C$ misses the closed inner edge $\mu e_i$, then
\begin{equation}\label{eq-inner-forcing}
\mu V_i\in U_i,\qquad \mu V_{i+1}\in U_{i+1},\qquad
\mu e_i\subseteq U_i\cup U_{i+1}.
\end{equation}
\end{corollary}
\begin{proof}
Rotate to $i=0$. Let $K=\operatorname{conv}(O,\mu V_1,\mu V_2,\mu V_3)$,
the two upper inner sectors that do not contain $\mu V_0$.
For $X\in K$, the segment $[V_0,X]$ meets the line $OV_1$,
since $V_0$ and $K$ lie on opposite sides of that line (with equality
allowed for $X$). Both endpoints of the segment lie in the closed
horizontal strip between $OV_0$ and the line through $\mu V_1,\mu V_2$.
Within this strip, the line $OV_1$ is exactly $[O,\mu V_1]$
(Figure~\ref{fig:inner-localization}). If $X$ belonged to $U_0$,
convexity would put the crossing point in $U_0$, contrary to
Lemma~\ref{lem-inner}. Reflection excludes the two lower nonincident
sectors as well.

On the relative interior of $\mu e_i$, the sector inclusion leaves
only $U_i,U_{i+1}$. At $\mu V_i$ it leaves $U_{i-1},U_i,U_{i+1}$,
and Lemma~\ref{lem-inner} excludes the two neighbors. The same holds
at $\mu V_{i+1}$ with the indices shifted. If $U_C$ misses the edge,
the assumed cover now gives \eqref{eq-inner-forcing}.
\end{proof}

\begin{definition}[Inner boundary reaches]\label{def-inner-boundary-reaches}
Whenever $\mu V_i\in U_i$, its \emph{inner boundary reaches}
$\widehat A_i,\widehat B_i$ are defined by the covered intervals
$$
\begin{aligned}
U_i\cap\mu e_{i-1}
&=\{\mu V_i+t\mathbf u_i:0\le t<\widehat A_i\},\\
U_i\cap\mu e_i
&=\{\mu V_i+t\mathbf v_i:0\le t<\widehat B_i\}.
\end{aligned}
$$
These lengths are measured from $\mu V_i$ in Euclidean units,
not as fractions of the inner edges. The terminal points are excluded.
\end{definition}
Convexity and relative openness give an initial interval on
each inner edge; Lemma~\ref{lem-inner} excludes the other inner vertex.
Thus $0<\widehat A_i,\widehat B_i\le\mu$.
We now identify the possible triangle form and compute these lengths.

\begin{lemma}[Inner-vertex containment and wedge reaches]\label{lem-inner-reaches}
Let $U_i$ be a normalized $V$-triangle. If $\mu V_i\in U_i$, then
$U_i$ is a tilted wedge triangle, with $0<k_i<1$.
Its inner boundary reaches are
\begin{equation}\label{eq-inner-reaches}
\widehat A_i=A_i-(1-\mu)(1-k_i),\qquad
\widehat B_i=B_i-(1-\mu)k_i.
\end{equation}
They satisfy
$$
\widehat A_i,\widehat B_i>0,\qquad
\mu-\widehat A_i-\widehat B_i
=1-A_i-B_i=\delta_i>0.
$$
\end{lemma}
\begin{proof}
Write $d=1-\mu$, so $\mu V_i=(d,d)_i$. In non-wedge form, the
side joining the two triangle vertices in $H$ requires
$x+py<D-pA_i-B_i$. Since $A_i,B_i\ge\mu$ and $D<1+p$,
\[
 D-pA_i-B_i<(1+p)(1-\mu)=(1+p)d.
\]
Thus this side excludes $(d,d)_i$. In wedge form with $k_i=0$,
the side $x<A_i$ excludes it as well, since $A_i=1-B_i\le d$.
Reflection gives the same exclusion at $k_i=1$. Hence $U_i$ is a
tilted wedge, and $\delta_i>0$ by Lemma~\ref{lem-contact-deficit}.

Moving distance $t\ge0$ in the direction of $\mu V_{i-1}$ gives
$(d+t,d)_i$. Substitution into the strict side inequalities
\eqref{eq-Qform} of Lemma~\ref{lem-wedge-sides} gives
$$
(1-k_i)d+t<A_i,\qquad k_i d-(1-k_i)t<B_i.
$$
Both inequalities hold at $t=0$. As $t$ increases, the second
left-hand side decreases, so the first side determines the exit at
$t=A_i-(1-k_i)d$.
In the direction of $\mu V_{i+1}$, the point is $(d,d+t)_i$, and
the inequalities instead give
$$
(1-k_i)d-k_i t<A_i,\qquad k_i d+t<B_i.
$$
Here the second side determines the exit at $t=B_i-k_i d$.
Both exit distances are positive, and their sum is
$$
\bigl(A_i-(1-k_i)d\bigr)+\bigl(B_i-k_i d\bigr)
=A_i+B_i-(1-\mu)=\mu-\delta_i<\mu.
$$
Thus both exits occur before the other inner vertices, proving
\eqref{eq-inner-reaches} and the deficit identity. Their total
decrease is $1-\mu$, exactly the decrease in edge length, so their
absolute deficit remains $\delta_i$.
\end{proof}

The next lemma compares the same triangles at both scales. Their preserved
deficits accumulate along consecutive covered edges. Three consecutive
triangles would require more total deficit than simultaneous coverage permits.

\begin{definition}[Inner--outer chain]\label{def-inner-outer-chain}
For $2\le\ell\le3$, cyclically relabel distinct consecutive normalized
vertex triangles as $U_1,\ldots,U_\ell$. They form an
\emph{inner--outer chain} if each successive pair covers its common
outer edge and the corresponding inner edge:
$$
e_j\subseteq U_j\cup U_{j+1},\qquad
\mu e_j\subseteq U_j\cup U_{j+1}
\qquad(1\le j<\ell).
$$
\end{definition}

\begin{figure}
 \input{figures/inner-outer-chain.tex}%
 \caption{A schematic three-triangle inner--outer chain. The shaded blobs represent $U_1,U_2,U_3$ with their assigned outer and inner vertices. The pairs $U_1,U_2$ and $U_2,U_3$ cover the highlighted edge pairs $(e_1,\mu e_1)$ and $(e_2,\mu e_2)$, respectively. The blobs illustrate the assumed coverage without prescribing unit-triangle shapes; Lemma~\ref{lem-chain} rules out such a chain for normalized vertex triangles.}\label{fig:chain}
 \end{figure}
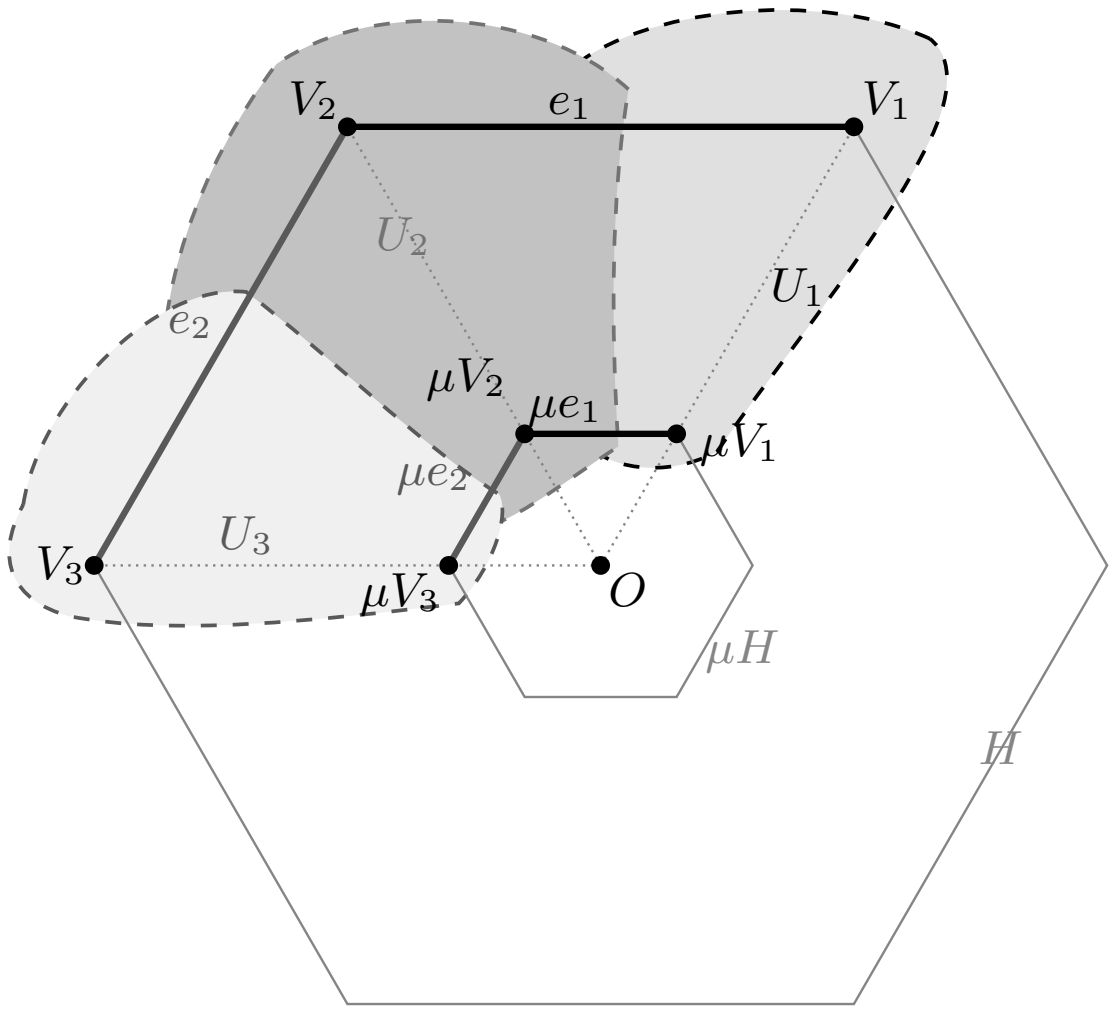

\begin{lemma}[Inner--outer chain obstructions]\label{lem-chain}
No three consecutive vertex triangles form an inner--outer chain.
In a two-triangle inner--outer chain, both triangles are tilted wedges
and their orientation parameters satisfy $\mu<k_j<1-\mu$ for $j=1,2$.
\end{lemma}
\begin{proof}
Suppose $U_1,\ldots,U_\ell$ form an inner--outer chain, with
$\ell=2$ or $3$ (Figure~\ref{fig:chain} shows the latter case). On each
covered inner edge, neither triangle contains the opposite endpoint by
Lemma~\ref{lem-inner}. Thus each $U_j$ contains its own inner vertex.
Lemma~\ref{lem-inner-reaches} makes it a tilted wedge with positive
inner reaches satisfying
$\widehat A_j+\widehat B_j=\mu-\delta_j$.

Put $S=\sum_{j=1}^{\ell}\delta_j$ and
$r=\min_{1\le j\le\ell}\{k_j,1-k_j\}\in(0,1/2]$. We claim that
\begin{equation}\label{eq-chainineq}
\frac{\ell}{2}r(1-r)<S<\min\{\mu,(1-\mu)r\}.
\end{equation}
For the lower bound, each $k_j$ lies in $[r,1-r]$. On this interval
$k_j(1-k_j)\ge r(1-r)$, so Lemma~\ref{lem-contact-deficit} gives
$\delta_j>r(1-r)/2$.

For the upper bounds, coverage of a closed edge requires the two
reaches to overlap, because their terminal points are excluded.
Hence $B_j+A_{j+1}>1$ and $\widehat B_j+\widehat A_{j+1}>\mu$.
Substituting the two expressions for $\delta_{j+1}$ gives
\begin{equation}\label{eq-mixed-monotone}
B_j-B_{j+1}>\delta_{j+1},\qquad
\widehat B_j-\widehat B_{j+1}>\delta_{j+1}.
\end{equation}
Summing the inner inequalities and adding $\delta_1$ yields
\[
 S<\delta_1+\widehat B_1-\widehat B_\ell
   =\mu-\widehat A_1-\widehat B_\ell<\mu.
\]

To bound $S$ in terms of $k_j$, fix $j$ and switch from inner to
outer reaches at $U_j$. Sum the inner inequalities in
\eqref{eq-mixed-monotone} over the edges before $U_j$, and the outer
inequalities over the edges after it. The $\ell-1$ comparisons account
for $\delta_2,\ldots,\delta_\ell$ exactly once, including when $j$ is
an endpoint. Adding $\delta_1$ gives
\[
\begin{aligned}
 S &< \delta_1+(\widehat B_1-\widehat B_j)+(B_j-B_\ell)\\
   &= (B_j-\widehat B_j)+(\mu-\widehat A_1-B_\ell)
    <(1-\mu)k_j .
\end{aligned}
\]
Here $B_j-\widehat B_j=(1-\mu)k_j$ by \eqref{eq-inner-reaches},
whereas $B_\ell\ge\mu$ and $\widehat A_1>0$.
Reading the chain in reverse interchanges $A,B$ and replaces $k_j$
by $1-k_j$. It gives $S<(1-\mu)(1-k_j)$ for every $j$.
Taking the minimum proves \eqref{eq-chainineq}.

If $\ell=3$, the upper bounds give $S+S/r<\mu+(1-\mu)=1$.
But the lower bound gives $S+S/r>\tfrac32(1-r^2)\ge9/8$, since
$r\le1/2$. This excludes the three-triangle chain. If $\ell=2$,
the inequalities $r(1-r)<S<(1-\mu)r$ give $r>\mu$.
As $r\le k_j\le1-r$, this proves the asserted orientation bounds.
\end{proof}

\begin{lemma}[The global minimum avoids gap endpoints]\label{lem-mingap}
Every missing edge satisfies
$B_i>\mu$ and $A_{i+1}>\mu$.
\end{lemma}
\begin{proof}
Suppose a missing edge has $B_i=\mu$. By the
missing-edge criterion~\eqref{eq-missing} and boundary
localization from the setup, its gap endpoint
$Q=(1-\mu)V_i+\mu V_{i+1}$ lies in $U_C$.
The scale $\mu$ is chosen to convert this boundary reach into an
exact unit separation. Indeed, $V_{i+1}-V_i=V_{i+2}$, so putting
$P=\mu V_{i+2}$ gives $Q-P=V_i$.
Thus $OV_iQP$ is a parallelogram, $PQ=OV_i=1$, and
$PQ\parallel OV_i$; see Figure~\ref{fig:minimum-gap-tangent}.
By the regular hexagon's symmetry, the line $\ell$ through $P$ and
$\mu V_{i+4}$ is perpendicular to $PQ$, with $\mu V_{i+3}$
on its side away from $Q$. This line is tangent at $P$ to the
unit circle centered at $Q$, and both closed inner edges
$\mu e_{i+2}$ and $\mu e_{i+3}$ lie in the closed half-plane
away from $Q$. Every point on these edges is therefore at distance
at least one from $Q$. Since two points of an open unit triangle
have distance strictly less than one, $U_C$ misses the closed edges
$\mu e_{i+2}$ and $\mu e_{i+3}$. In particular, it contains none of
$\mu V_{i+2},\mu V_{i+3},\mu V_{i+4}$.

 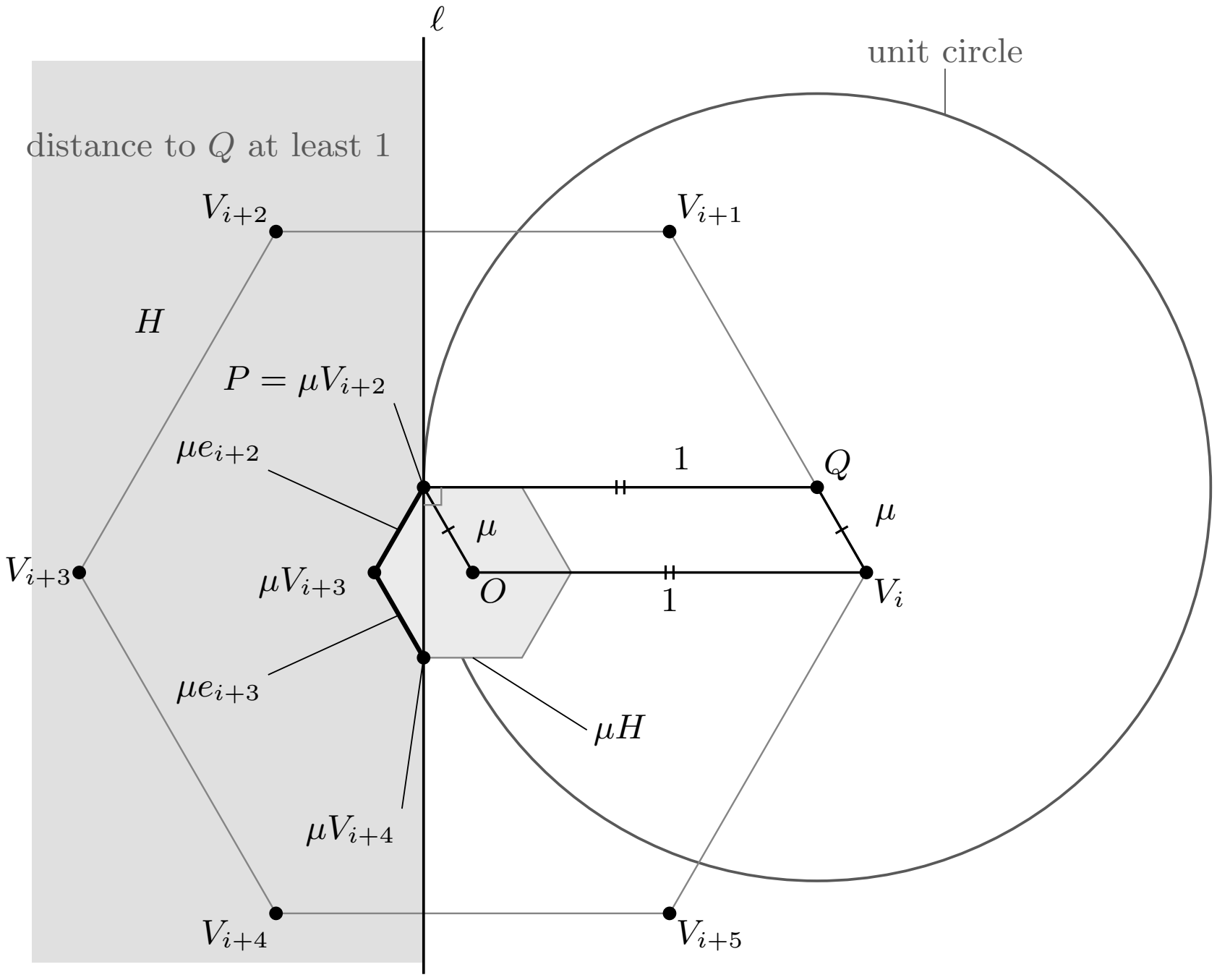
\begin{figure}
 \input{figures/minimum-gap-tangent.tex}%
 \caption{Tangent separation in Lemma~\ref{lem-mingap}, illustrated at $\mu=1/4$. The parallelogram gives $PQ=OV_i=1$. Both opposite closed inner edges lie on or beyond the tangent $\ell$, so every point on them has distance at least one from $Q$. An open unit triangle containing $Q$ therefore misses them. The shaded half-plane is clipped to the diagram.}\label{fig:minimum-gap-tangent}
 \end{figure}

By the definition of the global minimum, every boundary reach
is at least $\mu$. Applying the inner-edge forcing conclusion of
Corollary~\ref{cor-innerlocal} gives
$$
\mu e_{i+2}\subseteq U_{i+2}\cup U_{i+3},\qquad
\mu e_{i+3}\subseteq U_{i+3}\cup U_{i+4},
$$
and $\mu V_j\in U_j$ for $j=i+2,i+3,i+4$.
The outer counterparts $e_{i+2},e_{i+3}$ are nonmissing, because
$e_i$ is missing and the boundary localization argument in
the setup shows that all missing edges are adjacent. Thus
$U_{i+2},U_{i+3},U_{i+4}$ form an inner--outer chain at scale
$\mu$, contradicting the three-triangle conclusion of
Lemma~\ref{lem-chain}.

Reflection across the perpendicular bisector of $e_i$ exchanges
$V_i$ with $V_{i+1}$ and $B_i$ with $A_{i+1}$.
The same argument therefore excludes $A_{i+1}=\mu$.
\end{proof}

We retain the fixed labels $B_5=\mu$.

\begin{definition}[Loss comparison function]\label{def-loss-comparison}
For a real parameter $t$, set $U(t)=2t-5t^2$.
\end{definition}

\begin{proposition}[Unique supercritical triangle and remaining area budget]\label{prop-minimum}
The edge $e_5$ is nonmissing, and $U_0$ is the unique supercritical
triangle. It has non-wedge form and $A_0>1-\mu$. Moreover,
$0<\mu<1/3$, and the remaining area budget satisfies
\begin{equation}\label{eq-remaining-budget}
w(U_C)+\sum_{j=1}^{5}\bigl(w(U_j)-\mu^2\bigr)
<1-A_0^2-5\mu^2<2\mu(1-3\mu).
\end{equation}
Each of the other five vertex triangles satisfies
\begin{equation}\label{eq-Ubound}
w(U_j)<1-A_0^2-4\mu^2<U(\mu)\le\tfrac15
\qquad(1\le j\le5).
\end{equation}
\end{proposition}
\begin{proof}
Since $B_5=\mu$, Lemma~\ref{lem-mingap} makes $e_5$ nonmissing.
Its two reaches must overlap, so $A_0+\mu>1$. As $B_0\ge\mu$, we
also have $A_0+B_0>1$. Thus $U_0$ is supercritical, which forces
non-wedge form by Lemma~\ref{lem-contact-deficit}.

Corollary~\ref{lem-area} gives $w(U_0)>A_0^2$ and
$w(U_j)\ge\mu^2$ for $1\le j\le5$. Subtract $A_0^2+5\mu^2$
from the total budget~\eqref{eq-area-budget} to obtain the first
inequality in \eqref{eq-remaining-budget}. For the second, substitute
$A_0>1-\mu$. Every term on the left is nonnegative, so the right-hand
side is positive and $\mu<1/3$.

Dropping all but the $j$th excess loss and adding $\mu^2$ gives
\eqref{eq-Ubound}, since $2\mu-5\mu^2=1/5-5(\mu-1/5)^2$.
Any other supercritical triangle would have a reach greater than $1/2$
and hence loss greater than $1/4$ by \eqref{eq-super-loss}. This
contradicts \eqref{eq-Ubound}, proving uniqueness.
\end{proof}

\begin{figure}
 \input{figures/endpoint-projection.tex}%
 \caption{Endpoint projection in Corollary~\ref{cor-minimum-bounds}, illustrated by a non-wedge unit triangle with $A_0=39/50$, $B_0=3/10$, and $p=3$. The shaded region is $\overline U_0$; dashed sides and the exits $X,Y$ are excluded from $U_0$. The perpendicular foot $Z$ lies beyond $V_0$, with $ZV_0=B_0/2$ and $V_0X=A_0$. Hence $A_0+B_0/2=ZX\le |XY|\le1$.}\label{fig:endpoint-projection}
 \end{figure}
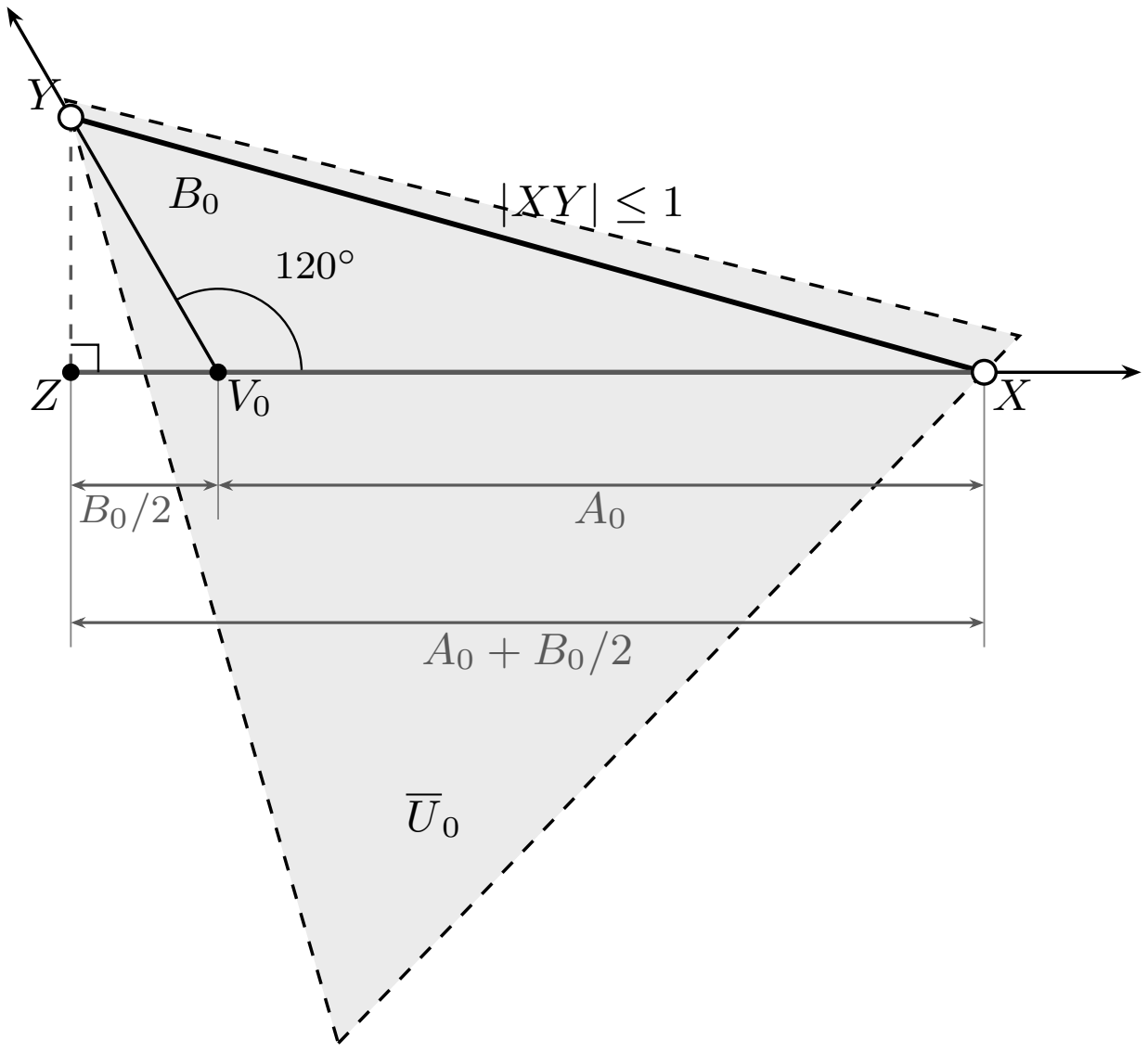

\begin{corollary}[Minimum and supercritical reach bounds]\label{cor-minimum-bounds}
\begin{equation}\label{eq-minbounds}
0<\mu<1/3,\quad A_0>1-\mu>2/3,\quad
\mu<B_0<\min\{2\mu,1/2\}.
\end{equation}
In particular, $A_0>B_0$, so $A_0=\max(A_0,B_0)$.
\end{corollary}
\begin{proof}
Proposition~\ref{prop-minimum} gives $\mu<1/3$ and $A_0>1-\mu>2/3$.
Let $X,Y$ be the boundary exits at distances $A_0,B_0$ from $V_0$.
They lie in $\overline U_0$, so $|XY|\le1$. The cosine rule at
$\angle XV_0Y=120^\circ$ gives
\begin{equation}\label{eq-diameter}
|XY|^2=A_0^2+A_0B_0+B_0^2\le1 .
\end{equation}
If $B_0\ge1/2$, the sum of the three terms would exceed its value
$37/36$ at $(A_0,B_0)=(2/3,1/2)$. Thus $B_0<1/2$.

The same angle puts the perpendicular foot from $Y$ to $V_0X$ a
distance $B_0/2$ beyond $V_0$ (Figure~\ref{fig:endpoint-projection}).
Hence $A_0+B_0/2$ is the length of the projection of $XY$ onto
$V_0X$. Since $Y$ lies off that line, $A_0+B_0/2<|XY|\le1$,
giving $B_0<2(1-A_0)<2\mu$.

Finally, if $B_0=\mu$, Lemma~\ref{lem-mingap} makes $e_0$ nonmissing.
Then $A_1>1-\mu$ and $B_1\ge\mu$, so $U_1$ would be supercritical,
contrary to Proposition~\ref{prop-minimum}. Hence $B_0>\mu$.
\end{proof}

%% file: figures/inner-sector-localization.tex
\begin{tikzpicture}[font=\small]
 \def\m{.3}
 \newcommand{\sectorpoints}{%
   \coordinate (O) at (0,0);
   \foreach \j in {0,...,5}{%
     \coordinate (V\j) at ({60*\j}:1);
     \coordinate (I\j) at ({60*\j}:\m);}
   \coordinate (X) at (-.06,.21);
   \coordinate (Y) at (intersection of O--I1 and V0--X);}
 \newcommand{\innersectors}{%
   \fill[ink!7] (O)--(I1)--(I2)--(I3)--cycle;
   \fill[teal!17] (I5)--(O)--(I1)--(I0)--cycle;
   \draw[construction] (I0)--(I1)--(I2)--(I3)--(I4)--(I5)--cycle;
   \draw[orange,line width=1.15pt] (I5)--(O)--(I1);}
 \begin{scope}[x=2.4cm,y=2.4cm]
   \sectorpoints
   \draw[construction] (V0)--(V1)--(V2)--(V3)--(V4)--(V5)--cycle;
   \foreach \j in {0,1,5}{\draw[construction,dashed] (O)--(V\j);}
   \innersectors
   \draw[boundary] (X)--(V0);
   \foreach \j/\pos in {0/right,1/above right,5/below right}
     {\node[point] at (V\j) {};\node[\pos] at (V\j) {$V_\j$};}
   \node[point] at (X) {};\node[above left] at (X) {$X$};
   \node[point] at (O) {};\node[below left] at (O) {$O$};
   \node[below left,text=teal] at (I4) {$\mu H$};
 \end{scope}
 \begin{scope}[xshift=5.8cm,x=7.2cm,y=7.2cm]
   \sectorpoints\innersectors
   \draw[construction] (I3)--(O)--(I0) (O)--(I2);
   \draw[boundary,-{Stealth[length=4pt]}] (X)--($(X)!.47!(V0)$)
     node[above right,align=center,inner sep=2pt] {toward\\$V_0$};
   \node[point] at (X) {};\node[above left] at (X) {$X$};
   \fill[white] (Y) circle (2.3pt);\fill[orange] (Y) circle (1.6pt);
   \node[below right] at (Y) {$Y$};
   \node[point] at (O) {};\node[below left] at (O) {$O$};
   \node at (-.18,.13) {$K$};
   \foreach \j/\pos in {0/right,1/above right,2/above left,3/left,5/below right}
     {\node[\pos] at (I\j) {$\mu V_\j$};}
 \end{scope}
\end{tikzpicture}

%% file: figures/inner-outer-chain.tex
\begin{tikzpicture}[x=3.35cm,y=3.35cm,
 chainlabel/.style={inner sep=1.3pt}]
 \colorlet{chainMiddle}{black!55}
 \path[use as bounding box] (-1.35,-1.02) rectangle (1.15,1.16);
 \coordinate (O) at (0,0);
 \foreach \i in {0,...,5}{
  \coordinate (V\i) at ({60*\i}:1);
  \coordinate (I\i) at ({60*\i}:.3);
 }

 \path[fill=black!12,draw=teal,line width=.7pt,dashed]
  (.65,1.04)
  .. controls (.43,1.14) and (.08,1.10) .. (-.06,.98)
  .. controls (-.035,.73) and (.025,.43) .. (-.035,.25)
  .. controls (.005,.19) and (.13,.17) .. (.23,.225)
  .. controls (.35,.40) and (.56,.65) .. (.65,.84)
  .. controls (.69,.92) and (.70,1.00) .. (.65,1.04) -- cycle;
 \path[fill=black!24,draw=chainMiddle,line width=.7pt,dashed]
  (.055,.94)
  .. controls (-.12,1.10) and (-.45,1.12) .. (-.64,.99)
  .. controls (-.80,.78) and (-.88,.52) .. (-.86,.35)
  .. controls (-.66,.29) and (-.42,.10) .. (-.25,.075)
  .. controls (-.19,.07) and (-.08,.16) .. (.035,.235)
  .. controls (.02,.47) and (.02,.73) .. (.055,.94) -- cycle;
 \path[fill=black!6,draw=orange,line width=.7pt,dashed]
  (-1.14,.12)
  .. controls (-1.11,.32) and (-.88,.56) .. (-.70,.54)
  .. controls (-.54,.42) and (-.36,.24) .. (-.20,.14)
  .. controls (-.18,.10) and (-.21,.00) .. (-.28,-.075)
  .. controls (-.56,-.11) and (-.85,-.14) .. (-1.05,-.10)
  .. controls (-1.16,-.07) and (-1.20,.01) .. (-1.14,.12) -- cycle;

 \draw[construction] (V0)--(V1)--(V2)--(V3)--(V4)--(V5)--cycle;
 \draw[construction] (I0)--(I1)--(I2)--(I3)--(I4)--(I5)--cycle;
 \foreach \i in {1,2,3}{\draw[construction,densely dotted] (O)--(V\i);}
 \draw[teal,line width=1.2pt] (V1)--(V2);
 \draw[teal,line width=1.2pt] (I1)--(I2);
 \draw[orange,line width=1.2pt] (V2)--(V3);
 \draw[orange,line width=1.2pt] (I2)--(I3);

 \foreach \i in {1,2,3}{\node[point] at (V\i) {};\node[point] at (I\i) {};}
 \node[point] at (O) {};
 \node[chainlabel,below right] at (O) {$O$};
 \node[chainlabel,above right] at (V1) {$V_1$};
 \node[chainlabel,above left] at (V2) {$V_2$};
 \node[chainlabel,left] at (V3) {$V_3$};
 \node[chainlabel,right] at (.18,.24) {$\mu V_1$};
 \node[chainlabel,above left] at (-.17,.31) {$\mu V_2$};
 \node[chainlabel,below left] at (I3) {$\mu V_3$};
 \node[chainlabel,text=teal,above] at (-.06,.866025403784) {$e_1$};
 \node[chainlabel,text=teal,above] at (-.07,.259807621135) {$\mu e_1$};
 \node[chainlabel,text=orange,above left] at (-.75,.433012701892) {$e_2$};
 \node[chainlabel,text=orange,left] at (-.24,.17) {$\mu e_2$};
 \node[text=teal] at (.39,.55) {$U_1$};
 \node[text=chainMiddle] at (-.39,.65) {$U_2$};
 \node[text=orange] at (-.70,.06) {$U_3$};
 \node[text=guide] at (.79,-.36) {$H$};
 \node[text=guide] at (.28,-.17) {$\mu H$};
\end{tikzpicture}

%% file: figures/minimum-gap-tangent.tex
\begin{tikzpicture}[x=3.6cm,y=3.6cm,
 callout/.style={draw=ink,line width=.35pt},
 figlabel/.style={inner sep=1.5pt,text=ink},
 lengthmark/.style={draw=ink,line width=.6pt}]
\path[use as bounding box] (-1.38,-1.10) rectangle (2.02,1.46);
\coordinate (O) at (0,0);
\coordinate (V0) at (1,0);
\coordinate (V1) at (.5,.8660254037844386);
\foreach \j in {2,...,5}{\coordinate (V\j) at ({60*\j}:1);}
\coordinate (Q) at (.875,.21650635094610965);
\coordinate (P) at (-.125,.21650635094610965);
\coordinate (I0) at (.25,0);
\coordinate (I1) at (.125,.21650635094610965);
\coordinate (I3) at (-.25,0);
\coordinate (I4) at (-.125,-.21650635094610965);
\coordinate (I5) at (.125,-.21650635094610965);
\coordinate (Ttop) at (-.125,1.36);
\coordinate (Tbottom) at (-.125,-1.02);

\begin{scope}
\clip (-1.12,-.99) rectangle (1.93,1.30);
\fill[orangefill,opacity=.6] (-1.38,-1.10) rectangle (-.125,1.46);
\end{scope}
\draw[orange,line width=.7pt] (Q) circle (1);
\draw[construction] (V0)--(V1)--(V2)--(V3)--(V4)--(V5)--cycle;
\fill[tealfill] (I0)--(I1)--(P)--(I3)--(I4)--(I5)--cycle;
\draw[construction] (I0)--(I1)--(P)--(I3)--(I4)--(I5)--cycle;
\draw[boundary] (O)--(V0)--(Q)--(P)--cycle;
\draw[boundary,line width=.7pt] (Tbottom)--(Ttop);
\draw[emphasis,line width=1.2pt] (P)--(I3)--(I4);

\draw[lengthmark] (.365,.198506351)--(.365,.234506351);
\draw[lengthmark] (.385,.198506351)--(.385,.234506351);
\draw[lengthmark] (.490,-.018)--(.490,.018);
\draw[lengthmark] (.510,-.018)--(.510,.018);
\draw[lengthmark] (-.078088457,.099253175)--(-.046911543,.117253175);
\draw[lengthmark] (.921911543,.099253175)--(.953088457,.117253175);
\node[figlabel,above] at (.53,.245) {$1$};
\node[figlabel,below] at (.50,-.025) {$1$};
\node[figlabel] at (.035,.105) {$\mu$};
\node[figlabel,right] at (1.005,.145) {$\mu$};
\draw[construction] ($(P)+(.045,0)$)--($(P)+(.045,-.045)$)
 --($(P)+(0,-.045)$);

\foreach \j/\pos/\lab in {
 0/below right/i,1/above right/{i+1},2/above left/{i+2},
 3/left/{i+3},4/below left/{i+4},5/below right/{i+5}}{
 \node[point] at (V\j) {};
 \node[\pos,figlabel] at (V\j) {$V_{\lab}$};
}
\node[point] at (O) {};\node[below right,figlabel] at (O) {$O$};
\node[point] at (Q) {};\node[above right,figlabel] at (Q) {$Q$};
\node[point] at (P) {};
\node[point] at (I3) {};
\node[point] at (I4) {};

\draw[callout] (P)--(-.20,.43);
\node[above left,figlabel] at (-.20,.43) {$P=\mu V_{i+2}$};
\node[left,figlabel] at (-.30,-.025) {$\mu V_{i+3}$};
\draw[callout] (I4)--(-.18,-.60);
\node[below left,figlabel] at (-.18,-.60) {$\mu V_{i+4}$};
\draw[callout] (-.1875,.108253175)--(-.52,.26);
\node[above left,figlabel] at (-.52,.26) {$\mu e_{i+2}$};
\draw[callout] (-.1875,-.108253175)--(-.52,-.26);
\node[below left,figlabel] at (-.52,-.26) {$\mu e_{i+3}$};
\node[figlabel] at (-.82,.64) {$H$};
\draw[callout] (0,-.216506351)--(.29,-.40);
\node[right,figlabel] at (.29,-.40) {$\mu H$};
\node[above right,figlabel] at (Ttop) {$\ell$};
\node[figlabel,text=orange] at (-.67,1.08) {distance to $Q$ at least $1$};
\draw[callout,orange] (1.20,1.162445)--(1.20,1.28);
\node[above,figlabel,text=orange] at (1.20,1.28) {unit circle};
\end{tikzpicture}

%% file: figures/endpoint-projection.tex
\begin{tikzpicture}[x=7cm,y=7cm,
 figlabel/.style={inner sep=1.4pt,text=ink},
 measure/.style={draw=orange,line width=.6pt,
   {Stealth[length=3pt]}-{Stealth[length=3pt]}},
 witness/.style={draw=guide,line width=.35pt},
 anglemark/.style={draw=ink,line width=.45pt}]
\path[use as bounding box] (-.36,-.80) rectangle (1.01,.45);
\coordinate (V0) at (0,0);
\coordinate (X) at (.78,0);
\coordinate (Y) at (-.15,.25980762113533157);
\coordinate (Z) at (-.15,0);
\coordinate (E0) at (.12230769230769228,-.68349389560218);
\coordinate (E1) at (.8156829375892286,.03708279652071207);
\coordinate (E2) at (-.15504240580492223,.27727502722834274);

\fill[tealfill] (E0)--(E1)--(E2)--cycle;
\draw[boundary,dashed] (E0)--(E1)--(E2)--cycle;
\node[figlabel] at (.22,-.45) {$\overline U_0$};

\draw[boundary,-{Stealth[length=4pt]}] (V0)--(.94,0);
\draw[boundary,-{Stealth[length=4pt]}] (V0)--(-.215,.3723909236273086);
\draw[emphasis,line width=1.1pt] (Y)--(X);
\node[figlabel,text=teal] at (.38,.17) {$|XY|\le1$};
\node[figlabel,right] at (-.06,.18) {$B_0$};
\draw[anglemark] (.085,0) arc[start angle=0,end angle=120,radius=.085];
\node[figlabel,font=\footnotesize] at (.10,.11) {$120^\circ$};

\draw[orange,dashed,line width=.65pt] (Y)--(Z);
\draw[orange,line width=1pt] (Z)--(X);
\draw[anglemark] ($(Z)+(.028,0)$)--($(Z)+(.028,.028)$)
 --($(Z)+(0,.028)$);

\draw[witness] (Z)--(-.15,-.28);
\draw[witness] (V0)--(0,-.15);
\draw[witness] (X)--(.78,-.28);
\draw[measure] (-.15,-.115)--(0,-.115);
\node[figlabel,font=\footnotesize,text=orange,below] at (-.095,-.115)
 {$B_0/2$};
\draw[measure] (0,-.115)--(.78,-.115);
\node[figlabel,text=orange,below] at (.39,-.115) {$A_0$};
\draw[measure] (-.15,-.255)--(.78,-.255);
\node[figlabel,text=orange,below] at (.315,-.255) {$A_0+B_0/2$};

\node[point] at (V0) {};\node[figlabel,below right] at (V0) {$V_0$};
\node[point] at (Z) {};\node[figlabel,below left] at (Z) {$Z$};
\node[openpoint] at (X) {};\node[figlabel,below right] at (X) {$X$};
\node[openpoint] at (Y) {};\node[figlabel,above left] at (Y) {$Y$};
\end{tikzpicture}

%% file: chapters/03-boundary-gaps.tex
\section{Exclusion of boundary gaps}\label{sec:gaps}

By Proposition~\ref{prop-minimum}, the shortest reach is $B_5=\mu$,
the edge $e_5$ is covered by its endpoint triangles, and $U_0$ is
the unique supercritical vertex triangle. A gap on any other edge
would have to be covered by $U_C$. We first locate three vertices of
$\mu H$ in $U_C$, then use them to bound how close $U_C$ can come
to the initial vertex of an outer edge.

\begin{lemma}[Contacts with the inner edges]\label{lem-center-inner-edges}
The center triangle meets all six edges of $\mu H$.
\end{lemma}
\begin{proof}
Suppose $U_C$ misses $\mu e_i$. It also misses $e_i$, since for any
$Q\in U_C\cap e_i$ the segment $[O,Q]\subset U_C$ would contain
$\mu Q\in\mu e_i$. Only $U_i,U_{i+1}$ can then cover $e_i$, and
\eqref{eq-inner-forcing} shows that they cover $\mu e_i$ as well.
They form a two-triangle inner--outer chain.

By Lemma~\ref{lem-chain} each triangle of the chain is a wedge with
$\mu<k<1-\mu$, and hence differs from the non-wedge $U_0$.
By \eqref{eq-Qloss} each loses at least
$k(1-k)\ge\mu(1-\mu)$. Together their losses above the two allowances
of $\mu^2$ are at least
\[
 2\bigl(\mu(1-\mu)-\mu^2\bigr)=2\mu(1-2\mu)>2\mu(1-3\mu).
\]
This exceeds the entire remaining area budget in
\eqref{eq-remaining-budget}.
\end{proof}

\begin{lemma}[Alternating inner vertices]\label{lem-alternating-inner}
The center triangle contains all three even vertices
$\mu V_0,\mu V_2,\mu V_4$ or all three odd vertices
$\mu V_1,\mu V_3,\mu V_5$.
\end{lemma}
\begin{proof}
Each open side half-plane of $U_C$ meets all six inner edges by
Lemma~\ref{lem-center-inner-edges}. The vertices it omits form a
consecutive block around $\mu H$. A block of two or more would contain
both endpoints of an edge, so the entire edge would miss the half-plane.
Thus a half-plane can omit only the unique vertex farthest in its
outward normal direction. If this maximum is tied, it omits no vertex.

The three outward normals differ by $120^\circ$. Rotation by
$120^\circ$ advances the maximizing vertices of $\mu H$ by two
indices. Thus either the maxima are tied in all three directions,
or the three possible omissions have the same parity.
In either case $U_C$ contains an alternating triple.
\end{proof}

\begin{lemma}[Boundary contacts of the center triangle]\label{lem-two-edge-blocker}
If $Q=(1-v)V_i+vV_{i+1}\in U_C$, with $0<v<1$, then $v>2\mu$.
\end{lemma}
The parameter $v=|V_iQ|$ measures distance along a unit outer edge.

\begin{proof}
Rotate the labels to take $i=0$. Measure distances from $C=\mu V_3$,
the inner vertex opposite $V_0$. We first show that
\[
                 |P-C|^2\le 1+\mu^2 \qquad(P\in U_C).
\]
Lemma~\ref{lem-alternating-inner} gives two cases.
If $U_C$ contains the three odd inner vertices, it contains $C$ itself,
and its unit diameter gives the stronger bound $|P-C|<1$.

Suppose instead that $U_C$ contains the even triple. Put $X=\mu V_2$,
$Y=\mu V_4$. The even triangle has center $O$ and circumradius $\mu$.
Reflecting it across its side $XY$ sends $O$ to $C=\mu V_3$. The power
of $P$ with respect to the reflected circumcircle is $|P-C|^2-\mu^2$.

Take three points $P,A,B$ in any closed unit equilateral triangle.
Let $Z$ and $r$ be the center and circumradius of the equilateral
triangle erected on one fixed side of directed $AB$, taking $Z=A$
and $r=0$ when $A=B$. We claim that
\[
                         |P-Z|^2-r^2\le1 .
\]
The left-hand side is convex in $P$. With $P,B$ fixed it equals
$|P-Z|^2-|B-Z|^2$, which is affine in $Z$. The center $Z$ is
obtained from $A$ by a fixed rotation and dilation about $B$, so
the expression is affine in $A$. Using $r=|A-Z|$ gives the same
conclusion in $B$. Its maximum is therefore attained with $P,A,B$
at vertices of the unit triangle.

If $A=B$, the bound follows from the unit diameter. If $P=A$ or
$P=B$, the power is zero. For three distinct vertices, $Z$ is
either the unit triangle's circumcenter or its reflection across $AB$.
In the first case the power is zero. In the second, the altitude
$h=\sqrt3/2$ gives $|P-Z|=h+h/3$ and $r=2h/3$, so the power is one.
Applying the bound in $\overline U_C$ with $A=X$, $B=Y$, $Z=C$ gives
$|P-C|^2\le1+\mu^2$.

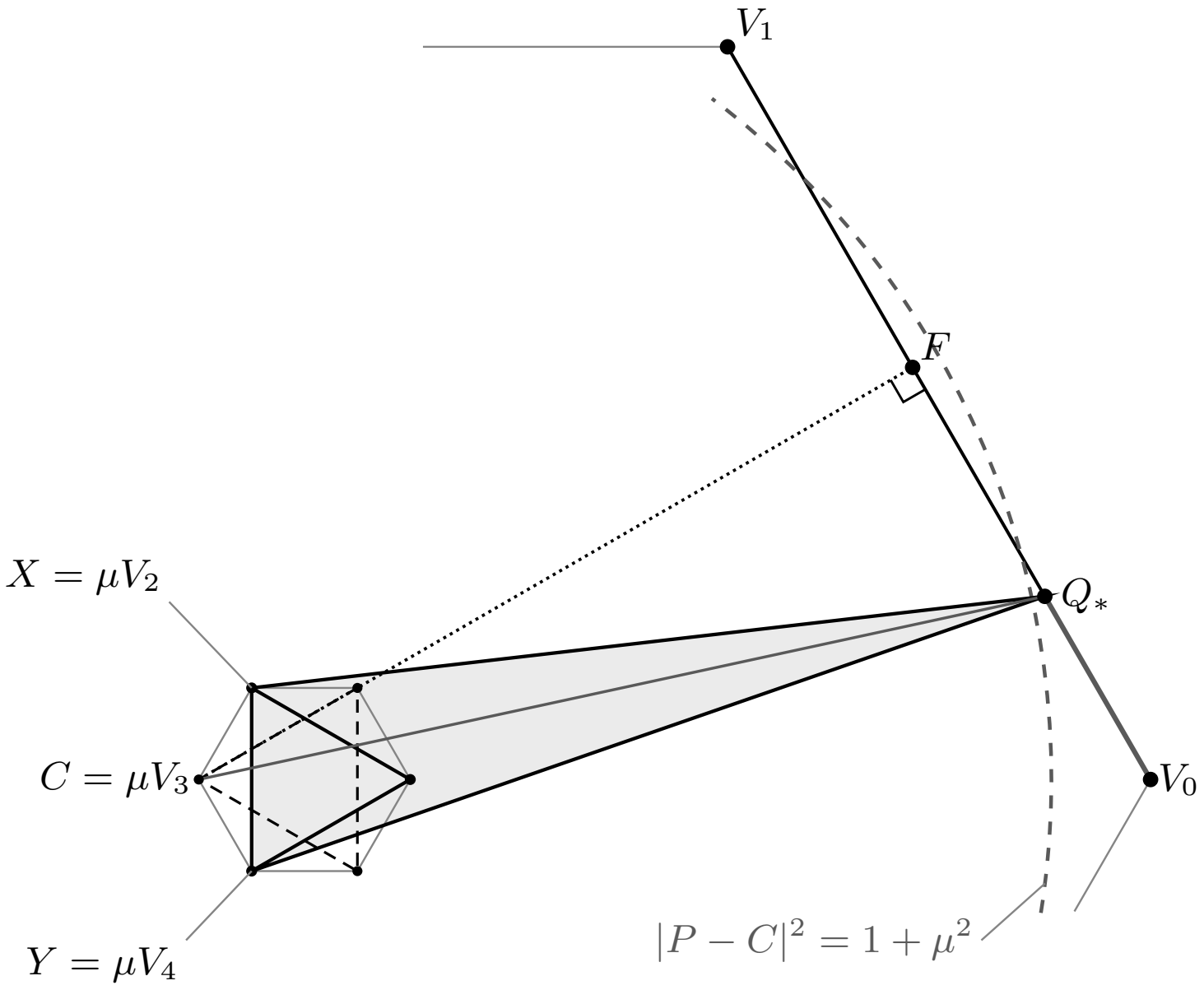
\begin{figure}
\centering
\begin{tikzpicture}[x=6.8cm,y=6.8cm,font=\small,
 tag/.style={inner sep=1.5pt,text=ink}]
 \def\m{.125}
 \foreach \j in {0,...,5}{%
   \coordinate (V\j) at ({60*\j}:1);
   \coordinate (I\j) at ({60*\j}:\m);}
 \coordinate (Q) at ($(V0)!{2*\m}!(V1)$);
 \coordinate (F) at ($(V0)!(I3)!(V1)$);
 \pgfmathsetmacro{\radiusbound}{sqrt(1+\m*\m)}
 \draw[construction] ($(V1)!.36!(V2)$)--(V1)--(V0)--($(V0)!.18!(V5)$);
 \draw[ink,line width=.75pt] (V0)--(V1);
 \fill[tealfill] (I2)--(Q)--(I4)--cycle;
 \draw[orange,dashed,line width=.85pt]
   ($(I3)+(-9:\radiusbound)$) arc[start angle=-9,end angle=53,radius=\radiusbound];
 \draw[construction] (I0)--(I1)--(I2)--(I3)--(I4)--(I5)--cycle;
 \draw[teal,line width=.8pt] (I4)--(Q)--(I2) (I0)--(I2)--(I4)--cycle;
 \draw[ink,densely dashed,line width=.6pt] (I1)--(I3)--(I5)--cycle;
 \draw[ink,densely dotted,line width=.7pt] (I3)--(F);
 \draw[ink,line width=.55pt]
   ($(F)+(210:.030)$)--($(F)+(210:.030)+(300:.030)$)--($(F)+(300:.030)$);
 \draw[orange,line width=1.15pt] (V0)--(Q);
 \draw[orange,line width=.65pt] (I3)--(Q);
 \foreach \j in {0,2,4}{\fill[teal] (I\j) circle (1.25pt);}
 \foreach \j in {1,3,5}{\fill[ink] (I\j) circle (1.15pt);}
 \foreach \c in {Q,F,V0,V1}{\node[point] at (\c) {};}
 \draw[construction] (I2)--(-.16,.21) node[tag,above left] {$X=\mu V_2$};
 \node[tag,left] at (I3) {$C=\mu V_3$};
 \draw[construction] (I4)--(-.14,-.19) node[tag,below left] {$Y=\mu V_4$};
 \node[tag,right=2pt] at (Q) {$Q_*$};
 \node[tag,above right] at (F) {$F$};
 \node[tag,right] at (V0) {$V_0$};
 \node[tag,above right] at (V1) {$V_1$};
 \draw[construction] ($(I3)+(-7:\radiusbound)$)--(.80,-.19)
   node[tag,left,text=orange] {$|P-C|^2=1+\mu^2$};
\end{tikzpicture}
\caption{Boundary contacts on $e_0$ at $\mu=1/8$. The dashed arc
bounds the disk in which $U_C$ must lie. The perpendicular foot $F$
lies beyond $Q_*$, so $Q_*$ is the closest point of the highlighted
segment to $C$. It lies outside the disk even though the three
distances among $Q_*,X,Y$ are all less than one.}
\label{fig:two-edge-obstruction}
\end{figure}

We now locate the initial part of $e_0$ relative to this disk.
Let $F$ be the perpendicular foot from $C$ to the line $V_0V_1$.
Since $|V_0C|=1+\mu$ and $\angle CV_0V_1=60^\circ$, we have
$|V_0F|=(1+\mu)/2>2\mu$ by $\mu<1/3$.
Thus the point $Q_*=(1-2\mu)V_0+2\mu V_1$ lies between $V_0$ and $F$
(Figure~\ref{fig:two-edge-obstruction}). Of the points in $[V_0,Q_*]$,
$Q_*$ is therefore closest to $C$.
Its Cartesian coordinates are $(1-\mu,\sqrt3\mu)$, so
\[
 |Q_*-C|^2=1+3\mu^2>1+\mu^2 .
\]
The whole segment misses $U_C$, so every boundary contact has $v>2\mu$.
\end{proof}

\begin{theorem}[No boundary gaps]\label{thm-gaps}
Every outer edge of a hypothetical cover is covered by its two endpoint
triangles, and the reaches satisfy $B_0>B_1>\cdots>B_5=\mu$.
\end{theorem}
\begin{proof}
Proposition~\ref{prop-minimum} gives coverage of $e_5$, and
Corollary~\ref{cor-minimum-bounds} gives $B_0<2\mu$. Starting at $e_0$, suppose
$B_j<2\mu$ for some $0\le j\le4$. If $e_j$ had a gap, the exit
of $U_j$, at distance $B_j$ from $V_j$, would be in that gap by
\eqref{eq-missing}. Only $U_C$ could cover the exit, contrary to
Lemma~\ref{lem-two-edge-blocker}. Thus $e_j$ is covered by its endpoint
triangles. Their intervals overlap, and $U_{j+1}$ is nonsupercritical, so
\[
 B_j+A_{j+1}>1\ge A_{j+1}+B_{j+1}.
\]
Hence $B_{j+1}<B_j<2\mu$. Induction covers $e_0,\ldots,e_4$ and
gives the stated order.
\end{proof}

%% file: chapters/04-forced-core.tex
\section{Two points missed by the vertex triangles}\label{sec:core}

We construct points $S$ and $T$ on opposite sides of $OV_0$. Once
the vertex triangles have been excluded, a cover would force $U_C$
to contain both points together with an alternating triple of inner
vertices.

Above $OV_0$, extend the inner edge $[\mu V_2,\mu V_1]$ to meet the
diagonal $[V_2,V_0]$ at $S$. On the lower edge $e_5$, let $X$ be the
exit of $U_5$ at distance $B_5=\mu$ from $V_5$. Then $X\in\overline U_5$,
and $X\in U_0$ because $|V_0X|=1-\mu<A_0$. Take $T$ to be the midpoint of $XS$.
If either $\overline U_0$ or $\overline U_5$ contains $S$, it also
contains $T$ by convexity. For these two triangles it will therefore
suffice to exclude $T$.

\begin{figure}
\centering
\begin{tikzpicture}[font=\small,
 vertexdot/.style={circle,fill=ink,inner sep=1.2pt},
 witness/.style={circle,fill=orange,inner sep=1.6pt}]
 \def\m{.2}
 \newcommand{\witnesspositions}{%
   \coordinate (O) at (0,0);
   \foreach \j in {0,...,5}{%
     \coordinate (V\j) at ({60*\j}:1);
     \coordinate (I\j) at ({60*\j}:\m);}
   \coordinate (S) at ($(V0)!\m!(V2)$);
   \coordinate (E) at ($(V5)!.5!(V0)$);
   \coordinate (X) at ($(V5)!\m!(V0)$);
   \coordinate (T) at ($(X)!.5!(S)$);}
 \begin{scope}[x=2.7cm,y=2.7cm]
   \witnesspositions
   \draw[construction] (V0)--(V1)--(V2)--(V3)--(V4)--(V5)--cycle;
   \draw[construction] (O)--(V0);
   \draw[ink!45,dashed,line width=.55pt] (V2)--(V4) (V1)--(V5);
   \filldraw[fill=tealfill,draw=teal] (I0)--(I1)--(I2)--(I3)--(I4)--(I5)--cycle;
   \draw[boundary] (V2)--(V0);
   \draw[emphasis] (I2)--(I1);
   \draw[teal,dashed,line width=.8pt] (I1)--(S);
   \foreach \j/\pos in {0/right,1/above right,2/above left,4/below left,5/below right}
     {\node[vertexdot] at (V\j) {};\node[\pos] at (V\j) {$V_\j$};}
   \node[vertexdot] at (O) {};\node[below] at (O) {$O$};
   \node[text=teal,below] at (-.12,-.20) {$\mu H$};
   \node[witness] at (S) {};\node[above right] at (S) {$S$};
   \node[witness] at (T) {};\node[right] at (T) {$T$};
 \end{scope}
 \begin{scope}[xshift=3.95cm,yshift=1.0cm,x=5cm,y=5cm]
   \witnesspositions
   \draw[construction] (O)--(V0);
   \draw[construction] (V5)--(O);
   \draw[boundary] (V5)--(V0);
   \draw[orange,line width=.95pt] (X)--(S);
   \foreach \r in {.25,.75}
     {\coordinate (mid) at ($(X)!\r!(S)$);
      \draw[orange,line width=.8pt] ($(mid)!2.5pt!90:(S)$)--($(mid)!2.5pt!-90:(S)$);}
   \draw[teal,-{Stealth[length=4pt]},line width=.95pt,shorten >=1.6pt] (E)--(T);
   \node[text=teal,above right,inner sep=1pt] at ($(E)!.5!(T)$) {$\mu$};
   \foreach \p/\pos/\name in {O/left/O,V0/right/V_0,V5/below left/V_5,E/right/E,X/below right/X}
     {\node[vertexdot] at (\p) {};\node[\pos] at (\p) {$\name$};}
   \node[witness] at (S) {};\node[above] at (S) {$S$};
   \node[witness] at (T) {};\node[left] at (T) {$T$};
 \end{scope}
\end{tikzpicture}
\caption{The two points at $\mu=1/5$. Left, the extension of the upper
edge of $\mu H$ meets $V_2V_0$ at $S$. The dashed chords $V_2V_4$ and
$V_1V_5$ are one unit apart, and $S$ and $T$ lie on the $V_0$ side of $V_1V_5$.
Right, the step from the edge midpoint $E$ to $T$ is parallel to $V_5O$
and has length $\mu$. Taking $|V_5X|=\mu$ makes $XT=TS$.}
\label{fig:two-witnesses}
\end{figure}
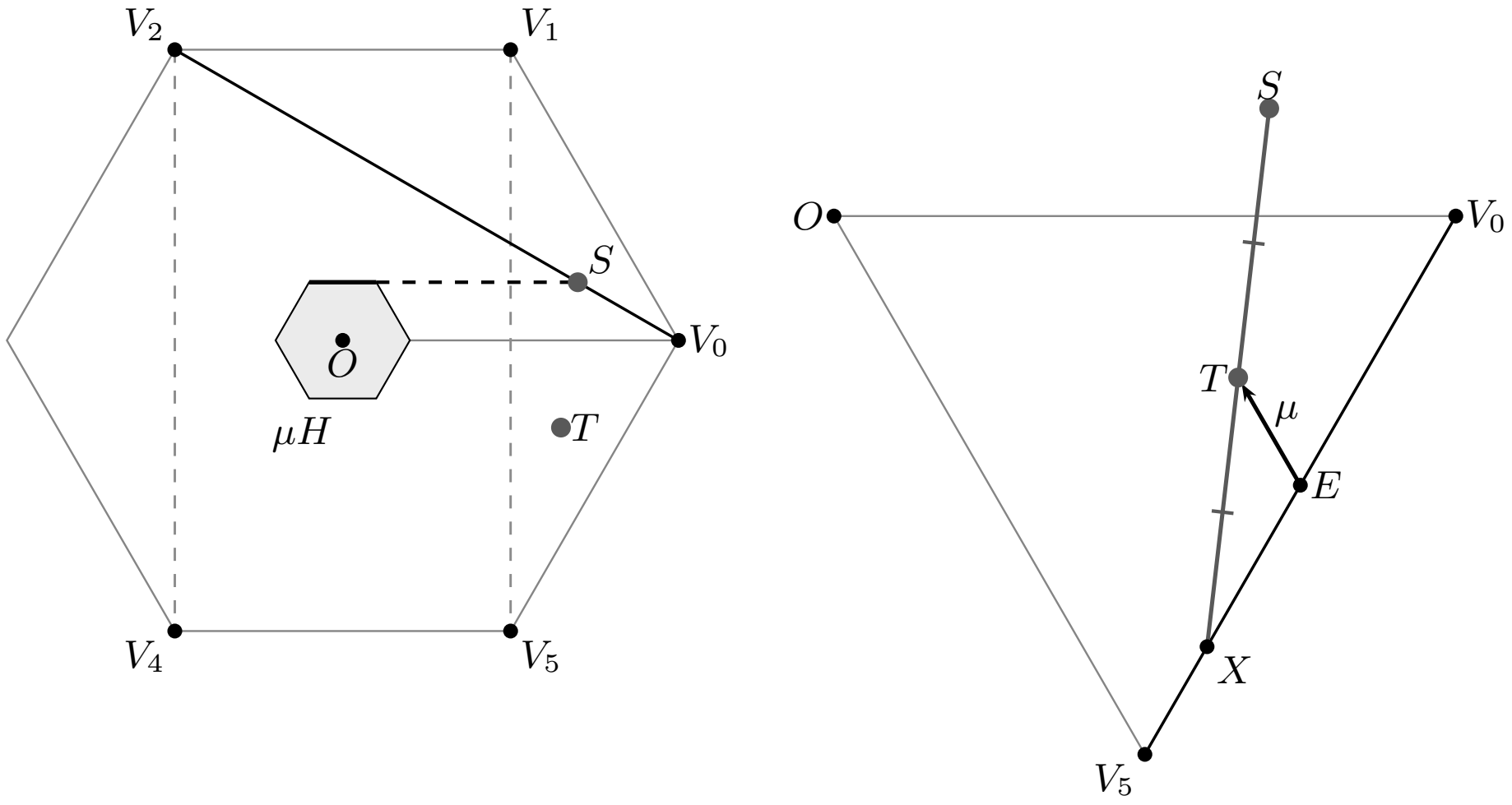

Writing $E$ for the midpoint of $e_5$, the constructions give
\[
 \begin{aligned}
 S&=(1-\mu)V_0+\mu V_2=(1-2\mu)V_0+\mu V_1,\\
 T&=\tfrac12(X+S)=E-\mu V_5
   =\tfrac12V_0+(\tfrac12-\mu)V_5.
 \end{aligned}
\]
Thus $T$ can also be drawn by moving $E$ a distance $\mu$ in the
direction from $V_5$ to $O$ (Figure~\ref{fig:two-witnesses}).
The final expressions place $S$ and $T$ in the interiors of
$\Delta_0$ and $\Delta_5$, respectively, since $0<\mu<1/3$.

To exclude $S$ and $T$ at the two neighboring vertices $V_1,V_5$,
we first bound the side directions there. The reaches needed for this estimate already follow
from boundary coverage. For $1\le j\le5$, Theorem~\ref{thm-gaps} and
Corollary~\ref{cor-minimum-bounds} give
\[
 B_j<B_0<\min(2\mu,1/2),\qquad
 A_j>1-B_{j-1}\ge 1-B_0>\max(1-2\mu,1/2).
\]
In particular $A_j>B_j$. The strictly decreasing $B_j$, together with
$A_0>1-\mu$, also show that $B_5=\mu$ is the unique minimizing reach.

\begin{lemma}[Orientations at $V_1$ and $V_5$]\label{lem-neighbor-orientations}
For $j\in\{1,5\}$, the orientation parameter of $U_j$ satisfies
$k_j<1/3$ in wedge form and $p_j<1/3$ in non-wedge form.
\end{lemma}
\begin{proof}
Write $A=A_j$, $B=B_j$, and $w=w(U_j)$. Then $A>\max(1-2\mu,1/2)$
and $A>B\ge\mu$ by the reach inequalities above.

For a wedge, write $k=k_j$ and put $\lambda=B/(A+B)<1/2$. By \eqref{eq-Qquant},
$w=\lambda^2+k(1-2\lambda)$. If $k\ge1/3$, then
\[
 w\ge\lambda^2+\tfrac13(1-2\lambda)
   =(\lambda-1/3)^2+2/9>1/5,
\]
contrary to \eqref{eq-Ubound}. Thus $k<1/3$.

For a non-wedge, write $p=p_j$, $D=D_j$. By \eqref{eq-Ubound},
$w<U(\mu)=2\mu-5\mu^2\le1/5$. By \eqref{eq-Pquant},
\[
 D^2(w-U(\mu))=p^2(A^2-U(\mu))+p\bigl((A+B)^2-U(\mu)\bigr)+B^2-U(\mu).
\]
The coefficients of $p^2$ and $p$ are positive since $A>1/2$.
If $p\ge1/3$, we obtain the contradiction
\[
 \begin{aligned}
 0>9D^2(w-U(\mu))
 &\ge A^2+3(A+B)^2+9B^2-13U(\mu)\\
 &>(1-2\mu)^2+3(1-\mu)^2+9\mu^2-13(2\mu-5\mu^2)
   =(2-9\mu)^2 .
 \end{aligned}\qedhere
\]
\end{proof}

\begin{lemma}[Only the endpoints of $e_5$ remain]\label{lem-two-points-away-from-e5}
Both $S$ and $T$ lie outside the closures of $U_1,U_2,U_3,U_4$.
\end{lemma}
\begin{proof}
In chart $0$ we have $S=(\mu,2\mu)_0$ and $T=(1/2,\mu)_0$.
Since $\mu<1/3$, both satisfy $x+y<1$ and hence lie strictly on the
$V_0$ side of the line $V_1V_5$, whose equation is $x+y=1$.
The parallel line $V_2V_4$ is one unit away, and $V_3$ lies beyond it.
Thus both points are more than one unit from $V_2,V_3,V_4$, which
excludes them from $\overline{U_2},\overline{U_3},\overline{U_4}$
by the unit diameter of each triangle.

The same diameter test excludes $T$ from $\overline{U_1}$. Indeed,
$V_1=(0,1)_0$, so the corner metric and $1-\mu>2/3$ give
\[
 |T-V_1|^2=\tfrac14+\tfrac12(1-\mu)+(1-\mu)^2
    >\tfrac14+\tfrac13+\tfrac49=\tfrac{37}{36}.
\]
Only $S$ still needs a side test. In chart $1$, $S=(1-\mu,\mu)_1$.
We show that every point of $\overline{U_1}$ with $y=\mu$ satisfies
$x\le1-B_1$.
Write $A=A_1$ and $B=B_1$. By Lemma~\ref{lem-neighbor-orientations},
the orientation parameter of $U_1$ is less than $1/3$. For a wedge,
the side through $(A,0)_1$ gives $x-ky\le A$, so $x\le A+k\mu$ on this slice.
Since $(1-k)/2>1/3>\mu$, the deficit bound
\eqref{eq-contact-deficit} gives $1-A-B\ge k(1-k)/2\ge k\mu$.
For a non-wedge, its side $x+py\le D-pA-B$ gives
$x\le D-p(A+\mu)-B$. Here $A+\mu>1-\mu>2/3$, while
\[
 D-1=\frac{p(1+p)}{D+1}<\frac{2p}{3}.
\]
Thus $x\le1-B_1$ on the slice in either case. But $B_1>B_5=\mu$,
so the first coordinate $1-\mu$ of $S$ strictly exceeds this bound.
\end{proof}

\begin{lemma}[Both points miss the vertex triangles]\label{lem-two-points-corners}
Both $S$ and $T$ lie outside the closures of all six vertex triangles.
\end{lemma}
\begin{proof}
By Lemma~\ref{lem-two-points-away-from-e5}, only $U_5$ and $U_0$ remain.
By the midpoint construction, it suffices to exclude $T$ from their closures.

In chart $5$ we have $E=(0,1/2)_5$ and $O-V_5$ has coordinates
$(1,1)$, so $T=(\mu,1/2+\mu)_5$.
The side through the exit $(0,B_5)_5=(0,\mu)_5$ bounds
$\overline{U_5}$ by $y\le\mu+(1-k)x$ for a wedge and by
$y\le\mu+(1+p)x$ for a non-wedge. By Lemma~\ref{lem-neighbor-orientations},
both slopes are less than $4/3$.
At $x=\mu$ both right-hand sides are less than $\mu+4\mu/3<\mu+1/2$,
so $T$ lies above this side.

For $U_0$, write $p=p_0$ and $D=\sqrt{1+p+p^2}$ in its non-wedge form.
The feasibility condition \eqref{eq-Pfeas} and the strict reaches
$A_0>1-\mu$, $B_0>\mu$ give
\[
 D\ge(1+p)A_0+B_0>1+p-p\mu.
\]
If $T$ belonged to $\overline{U_0}$, the third side in
\eqref{eq-Pform} would also give
\[
 D\ge \tfrac12+p\mu+pA_0+B_0>\tfrac12+p+\mu.
\]
Adding $p$ times the second bound to the first cancels $\mu$ and gives
\[
 (1+p)D>1+\tfrac32 p+p^2
       =\tfrac12\bigl((1+p)^2+D^2\bigr)\ge(1+p)D.
\]
This contradiction excludes $T$ from $\overline{U_0}$ and completes the proof.
\end{proof}

%% file: chapters/05-disk-envelope-and-contradiction.tex
\section{The four-point obstruction}\label{sec:separation}

\begin{figure}
 \input{figures/four-point-feet.tex}%
 \caption{%
At $\mu=1/5$, (a) the two alternating triangles intersect in the shaded
hexagon, whose left side is $AB$. (b) With $T\to S$ horizontal, the
$60^\circ$ lines through $B$ and $A$ meet the base line at $L$ and $R$.
An enclosing base must extend at least as far left as $L$ and as far
right as $R$.}\label{fig:four-point-feet}
 \end{figure}
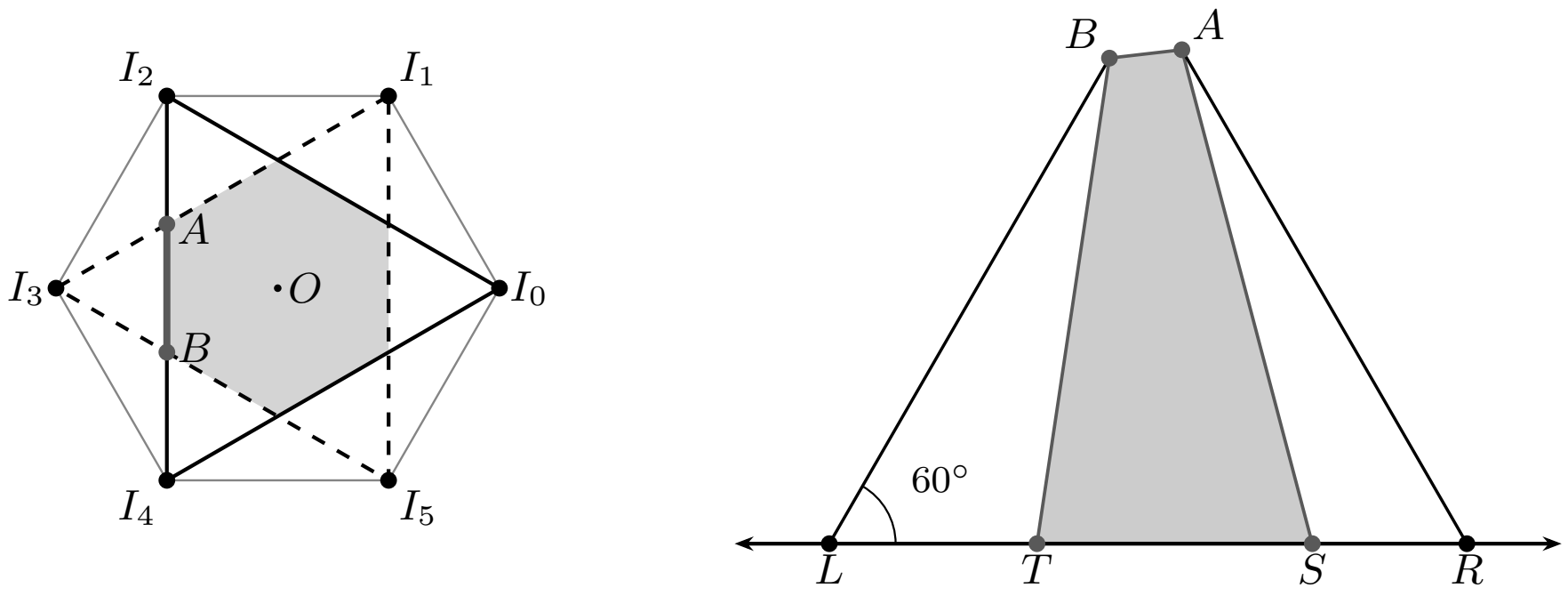

A cover forces $S,T$ into $U_C$ by Lemma~\ref{lem-two-points-corners}.
Write $I_j=\mu V_j$. By Lemma~\ref{lem-alternating-inner}, $U_C$
also contains either $I_0I_2I_4$ or $I_1I_3I_5$.
Their intersection is a regular hexagon centered at $O$. Its side
opposite $V_0$ is the segment $AB$ shown in Figure~\ref{fig:four-point-feet}(a).
In order from $I_2$ to $I_4$, the trisection points are
\[
 A=\tfrac13(2I_2+I_4)=\tfrac13(2I_3+I_1),\qquad
 B=\tfrac13(I_2+2I_4)=\tfrac13(2I_3+I_5).
\]
Thus either alternating triple forces $A,B\in U_C$. We will show that every
equilateral triangle enclosing $A,B,S,T$ has side length greater than one.

\begin{lemma}[Finite equilateral enclosure]\label{lem-support-sum}
Let $K$ be a convex polygon of positive area, and let $R$ denote
counterclockwise rotation by $120^\circ$. For a unit vector $n$, write
$s_K(n)=\max_{P\in K}n\cdot P$.
The minimum side length of an enclosing equilateral triangle with
outward normals $n,Rn,R^{-1}n$ is
\[
 \frac{2}{\sqrt3}
 \bigl(s_K(n)+s_K(Rn)+s_K(R^{-1}n)\bigr).
\]
A smallest enclosing equilateral triangle exists, and each such triangle
has a side containing an edge of $K$.
\end{lemma}
\begin{proof}
For fixed normals, a smallest enclosure is obtained by taking the three
supporting lines of $K$. The sum of the support values is translation
invariant because the normals add to zero. With the incenter as origin,
each support value equals the inradius, while the side length is
$2\sqrt3$ times the inradius. This proves the formula.

The displayed expression is continuous as $n$ varies over the unit circle,
so it attains its minimum. If no side of a minimizing triangle contained
an edge of $K$, each support would come from a single vertex, fixed
throughout a neighborhood of that orientation. There the displayed
expression has the form $g(\theta)=u\cos\theta+v\sin\theta$.
Since $K$ has positive area, $g>0$ and hence $g''=-g<0$.
Strict concavity excludes a minimum there.
\end{proof}

Use ordinary Cartesian coordinates with origin $B$ and horizontal
axis pointing in the direction $OV_0$. The definitions above and in
Section~\ref{sec:core} give
\[
  B=(0,0),\quad A=\bigl(0,\tfrac{\mu}{\sqrt3}\bigr),\quad
  T=\bigl(\tfrac34,\tfrac{2\mu-3/4}{\sqrt3}\bigr),\quad
  S=\bigl(1-\mu,\tfrac{2\mu}{\sqrt3}\bigr).
\]
For $0<\mu<1/3$, both $S$ and $T$ lie to the right of $AB$, and
$y_T<y_B<y_A<y_S$. The hull $K=\operatorname{conv}\{A,B,S,T\}$ therefore
has counterclockwise order $A,B,T,S$. By Lemma~\ref{lem-support-sum}, a
smallest enclosure has a side along one of the four edges $ST,SA,BT,AB$.
It therefore suffices to show that every enclosure with a side along any
of these edges has side length greater than one.

\emph{A lower bound for each base.}
Direct a hull edge $X\to Y$ so that $K$ is on its left, and put
\[
 d=Y-X,\qquad n=\frac{(d_y,-d_x)}{|d|}.
\]
Thus $n$ is the outward unit normal. An equilateral enclosure with a side
along $XY$ has outward normals $n,Rn,R^{-1}n$, where $R$ is the
$120^\circ$ rotation from Lemma~\ref{lem-support-sum}. If its side length
is $\ell$, that lemma gives, for any $Z,W\in K$,
\[
\begin{aligned}
 \ell
 &\ge \frac{2}{\sqrt3}
 \bigl(s_K(n)+s_K(Rn)+s_K(R^{-1}n)\bigr)\\
 &\ge \frac{2}{\sqrt3}
 \bigl(n\cdot X+(Rn)\cdot Z+(R^{-1}n)\cdot W\bigr).
\end{aligned}
\]
Expanding the rotations in the given Cartesian coordinates yields
\begin{equation}\label{eq:four-point-base}
 |d|\,\ell\ \ge\
 d\cdot(Z-W)+\frac{\det(d,Z-X)+\det(d,W-X)}{\sqrt3}.
\end{equation}
Only containment is used; $Z,W$ need not be contact points.
Geometrically, the $60^\circ$ lines through $Z,W$ force the two base
endpoints apart, as Figure~\ref{fig:four-point-feet}(b) shows for
$Z=A$, $W=B$. Table~\ref{tab:four-point-bounds} lists the four choices,
with $a=|SA|$, $b=|BT|$, and $c=|ST|$.
\begin{table}
\caption{The points used in \eqref{eq:four-point-base} for each
directed base and the resulting lower bound for the enclosing triangle’s side length $\ell$.}
\label{tab:four-point-bounds}
\begin{tabular}{@{}lccc@{}}
\toprule
Directed base & $Z$ & $W$ & Lower bound for $\ell$ \\
\midrule
$T\to S$ & $A$ & $B$ & $c+1/(4c)$ \\
$S\to A$ & $B$ & $T$ & $(a+1/a)/2$ \\
$B\to T$ & $S$ & $A$ & $b+(1/4-\mu/6)/b$ \\
$A\to B$ & $T$ & $S$ & $(5/2-\mu)/\sqrt3$ \\
\bottomrule
\end{tabular}
\end{table}

\begin{lemma}[The $ST$ enclosure]\label{lem-st-enclosure}
An enclosure with a side along $ST$ has side length
$\ell\ge c+1/(4c)>1$.
\end{lemma}
\begin{proof}
Use $Z=A$ and $W=B$ with the directed base $T\to S$. Its direction
vector is $d=S-T=(1/4-\mu,\sqrt3/4)$, so $c^2=1/4-\mu/2+\mu^2$.
The two terms in \eqref{eq:four-point-base} are
\[
 d\cdot(A-B)=\tfrac\mu4,\qquad
 \frac{\det(d,A-T)+\det(d,B-T)}{\sqrt3}
 =\tfrac12-\tfrac34\mu+\mu^2 .
\]
Their sum is $c^2+1/4$. Hence
\[
 c(\ell-1)\ge c^2+\tfrac14-c=(c-\tfrac12)^2>0,
\]
since $c^2=1/4-\mu(1/2-\mu)<1/4$.
\end{proof}

\begin{lemma}[The $SA$ enclosure]\label{lem-sa-enclosure}
An enclosure with a side along $SA$ has side length
$\ell\ge(a+1/a)/2>1$.
\end{lemma}
\begin{proof}
Use $Z=B$ and $W=T$ with the directed base $S\to A$. Here
$d=A-S=(\mu-1,-\mu/\sqrt3)$ and $a^2=1-2\mu+4\mu^2/3$. We have
\[
 d\cdot(B-T)=\tfrac34-\mu+\tfrac23\mu^2,\qquad
 \frac{\det(d,B-S)+\det(d,T-S)}{\sqrt3}=\tfrac14 .
\]
By \eqref{eq:four-point-base}, $a\ell\ge 1-\mu+2\mu^2/3=(a^2+1)/2$.
Since $1-a^2=2\mu(1-2\mu/3)>0$, it follows that
\[
 2a(\ell-1)\ge(a-1)^2>0.\qedhere
\]
\end{proof}

\begin{lemma}[The $BT$ enclosure]\label{lem-bt-enclosure}
An enclosure with a side along $BT$ has side length
$\ell\ge b+(1/4-\mu/6)/b>1$.
\end{lemma}
\begin{proof}
Use $Z=S$ and $W=A$ with the directed base $B\to T$. Now
$d=T-B=(3/4,(2\mu-3/4)/\sqrt3)$ and $b^2=3/4-\mu+4\mu^2/3$.
Since $B$ is the origin, the two terms in \eqref{eq:four-point-base} are
\[
 d\cdot(S-A)=\tfrac34-\mu+\tfrac23\mu^2,\qquad
 \frac{\det(d,S)+\det(d,A)}{\sqrt3}=\tfrac14-\tfrac\mu6+\tfrac23\mu^2 .
\]
Their sum gives $b\ell\ge b^2+1/4-\mu/6$. The horizontal separation
of $B$ and $T$ gives $b\ge3/4$. Therefore
\[
 b(\ell-1)\ge(b-\tfrac12)^2-\tfrac\mu6
 \ge\tfrac1{16}-\tfrac\mu6>0,
\]
where $\mu/6<1/18$.
\end{proof}

\begin{figure}
 \input{figures/four-point-ab.tex}%
 \caption{%
Here $U,L$ are the endpoints of the vertical base at $\mu=1/5$. The horizontal lines through $S,T$
split $UL$ into the three lengths in the bound.}\label{fig:four-point-ab}
 \end{figure}
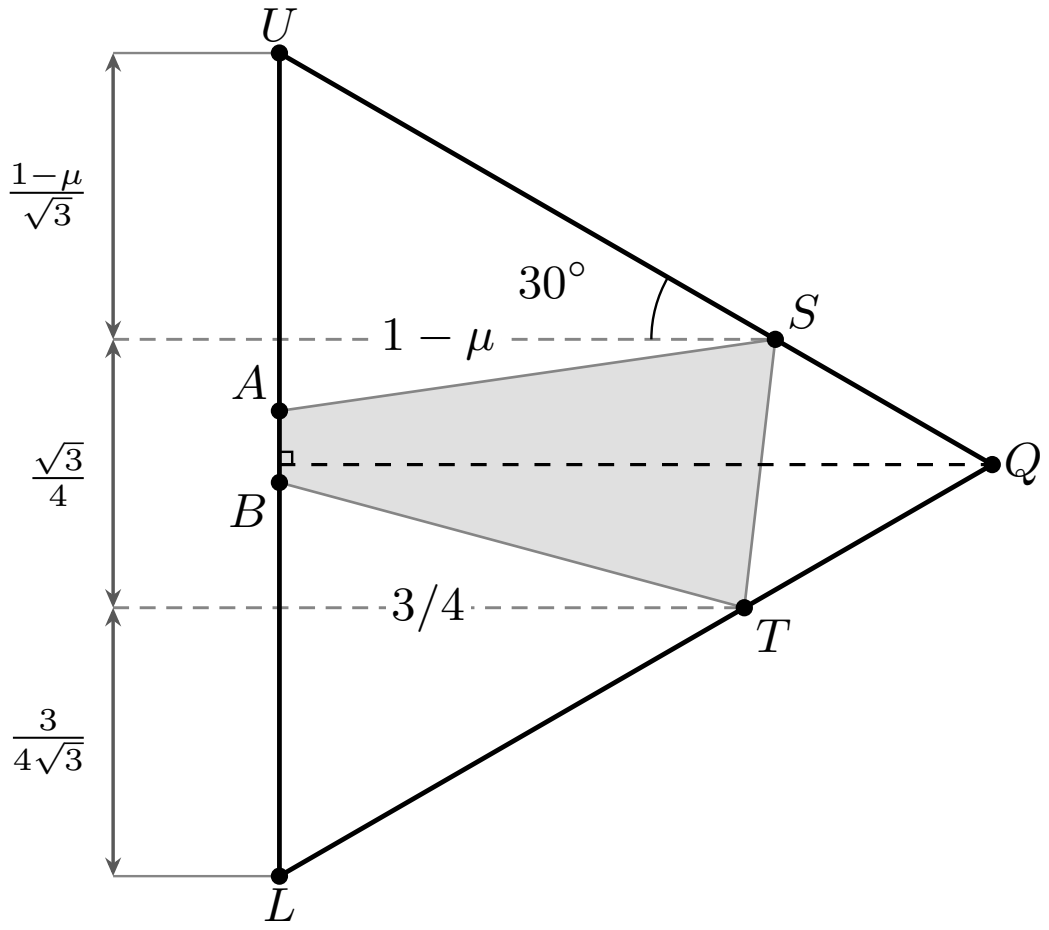

\begin{lemma}[The $AB$ enclosure]\label{lem-ab-enclosure}
An enclosure with a side along $AB$ has side length
$\ell\ge(5/2-\mu)/\sqrt3>1$.
\end{lemma}
\begin{proof}
Keep $AB$ vertical, with the triangle to its right as in
Figure~\ref{fig:four-point-ab}. Each sloping side makes an angle of
$30^\circ$ with the horizontal. The horizontal distance from $S$ to
$AB$ is $1-\mu$, so the upper endpoint must lie at least
$(1-\mu)/\sqrt3$ above $S$. Similarly the lower endpoint must lie
at least $3/(4\sqrt3)$ below $T$. Since $y_S-y_T=\sqrt3/4$,
\[
 \ell\ge
 \underbrace{\frac{1-\mu}{\sqrt3}}_{\text{above }S}
 +\underbrace{\frac{\sqrt3}{4}}_{y_S-y_T}
 +\underbrace{\frac{3}{4\sqrt3}}_{\text{below }T}
 =\frac{5/2-\mu}{\sqrt3}>\frac2{\sqrt3}>1.\qedhere
\]
\end{proof}

\begin{corollary}\label{cor-four-point-obstruction}
Every closed equilateral triangle enclosing $A,B,S,T$ has side length
greater than one.
\end{corollary}
\begin{proof}
A smallest enclosure has a side containing a hull edge by
Lemma~\ref{lem-support-sum}. Lemmas~\ref{lem-st-enclosure}--\ref{lem-ab-enclosure}
show that its side length exceeds one in every case.
\end{proof}

Now it remains to prove the main theorem.

\begin{proof}{(of the main Theorem~\ref{thm:main})}
Normalize a hypothetical cover by Lemma~\ref{lem-two-types}, and label
the supercritical vertex as $V_0$ by Proposition~\ref{prop-minimum}.
Lemma~\ref{lem-two-points-corners} puts $S$ and $T$ outside the closures
of all six vertex triangles. Since $A,B\in U_C$, the closed unit triangle
$\overline{U_C}$ must miss at least one of $S,T$ by Corollary~\ref{cor-four-point-obstruction}.
The missed point lies in the interior of $H$ and outside all seven
closures in the normalized configuration, contradicting the cover.
\end{proof}

%% file: figures/four-point-feet.tex
\begin{tikzpicture}[
  witness/.style={circle,fill=orange,inner sep=1.25pt},
  panel/.style={font=\small,text=ink}]
  \def\m{.2}
  \pgfmathsetmacro{\hh}{sqrt(3)/2}
  \begin{scope}[x=8.25cm,y=8.25cm]
    \foreach \j in {0,...,5}{\coordinate (I\j) at ({60*\j}:\m);}
    \coordinate (A) at ($(I2)!1/3!(I4)$);
    \coordinate (B) at ($(I2)!2/3!(I4)$);
    \draw[construction] (I0)--(I1)--(I2)--(I3)--(I4)--(I5)--cycle;
    \begin{scope}
      \clip (I0)--(I2)--(I4)--cycle;
      \fill[teal!17] (I1)--(I3)--(I5)--cycle;
    \end{scope}
    \draw[teal,line width=.8pt] (I0)--(I2)--(I4)--cycle;
    \draw[ink,dashed,line width=.8pt] (I1)--(I3)--(I5)--cycle;
    \draw[orange,line width=1.5pt] (A)--(B);
    \foreach \j/\pos in {0/right,1/above right,2/above left,
                         3/left,4/below left,5/below right}{
      \node[point] at (I\j) {}; \node[\pos] at (I\j) {$I_\j$};}
    \node[witness] at (A) {}; \node[right,yshift=-1pt] at (A) {$A$};
    \node[witness] at (B) {}; \node[right,yshift=1pt] at (B) {$B$};
    \fill[ink] (0,0) circle (.8pt); \node[right] at (0,0) {$O$};
  \end{scope}

  \begin{scope}[xshift=5.65cm,yshift=-1.9cm,x=4.7cm,y=4.7cm]
    \pgfmathsetmacro{\ex}{1/4-\m}
    \pgfmathsetmacro{\ey}{\hh/2}
    \pgfmathsetmacro{\cST}{veclen(\ex,\ey)}
    \coordinate (T) at (0,0);
    \coordinate (S) at (\cST,0);
    \foreach \p/\eta in {A/{\hh*(1/2-2*\m/3)},B/{\hh*(1/2-4*\m/3)}}{
      \coordinate (\p) at
        ({(-3*\ex/4+(\eta)*\ey)/\cST},{(3*\ey/4+(\eta)*\ex)/\cST});}
    \coordinate (rayB) at ($(B)+(240:1)$);
    \coordinate (rayA) at ($(A)+(300:1)$);
    \coordinate (L) at (intersection of T--S and B--rayB);
    \coordinate (R) at (intersection of T--S and A--rayA);

    \filldraw[fill=orangefill,draw=orange,line width=.7pt] (T)--(S)--(A)--(B)--cycle;
    \draw[boundary] (L)--(B) (R)--(A);
    \draw[teal,line width=.8pt] (L)--(R);
    \draw[teal,-{Stealth[length=4pt]},line width=.8pt] (L)--($(L)+(-.15,0)$);
    \draw[teal,-{Stealth[length=4pt]},line width=.8pt] (R)--($(R)+(.15,0)$);
    \draw[ink,line width=.42pt] ($(L)+(.105,0)$)
      arc[start angle=0,end angle=60,radius=.105];
    \node[font=\footnotesize] at ($(L)+(30:.205)$) {$60^\circ$};
    \foreach \p/\pos in {A/above right,B/above left,T/below,S/below}{
      \node[witness] at (\p) {}; \node[\pos] at (\p) {$\p$};}
    \foreach \p in {L,R}{
      \node[point,fill=teal] at (\p) {}; \node[below] at (\p) {$\p$};}
  \end{scope}
  \node[panel] at (0,-2.75) {(a) The common hexagon};
  \node[panel] at (6.5,-2.75) {(b) Intercepts on the line $TS$};
\end{tikzpicture}

%% file: figures/four-point-ab.tex
\begin{tikzpicture}[
  x=4.1cm,y=4.1cm,
  measure/.style={orange,line width=.65pt,
    {Stealth[length=3.5pt,width=3pt]}-{Stealth[length=3.5pt,width=3pt]}},
  level/.style={guide,densely dashed,line width=.55pt},
  dot/.style={circle,fill=ink,inner sep=1.15pt}]
  \def\m{.2}
  \pgfmathsetmacro{\hh}{sqrt(3)/2}
  \coordinate (A) at ({\m/2},{\hh*\m/3});
  \coordinate (B) at ({\m/2},{-\hh*\m/3});
  \coordinate (S) at ({1-\m/2},{\hh*\m});
  \coordinate (T) at ({.75+\m/2},{\hh*(\m-.5)});
  \coordinate (upperdir) at ($(S)+(150:1)$);
  \coordinate (lowerdir) at ($(T)+(210:1)$);
  \coordinate (Q) at (intersection of S--upperdir and T--lowerdir);
  \coordinate (U) at (intersection of A--B and S--upperdir);
  \coordinate (L) at (intersection of A--B and T--lowerdir);
  \coordinate (foot) at (A|-Q);
  \coordinate (scaleleft) at ([xshift=-11mm]A);

  \filldraw[fill=lightguide,draw=guide,line width=.5pt]
    (A)--(B)--(T)--(S)--cycle;
  \draw[level] (scaleleft|-S)--(S);
  \draw[level] (scaleleft|-T)--(T);
  \draw[guide,line width=.45pt] (scaleleft|-U)--(U) (scaleleft|-L)--(L);
  \draw[teal,line width=.9pt] (U)--(L)--(Q)--cycle;
  \draw[ink,dashed,line width=.6pt] (foot)--(Q);
  \draw[ink,line width=.45pt] ([yshift=2.4pt]foot) -| ([xshift=2.4pt]foot);

  \foreach \hi/\lo/\len in
    {U/S/{\frac{1-\mu}{\sqrt3}},S/T/{\frac{\sqrt3}{4}},T/L/{\frac{3}{4\sqrt3}}}{
    \draw[measure] (scaleleft|-\hi)--(scaleleft|-\lo)
      node[midway,left=2pt,text=ink] {$\len$};}
  \path (A|-S)--(S) node[pos=.32,fill=white,text=ink,inner sep=1pt] {$1-\mu$};
  \path (A|-T)--(T) node[pos=.32,fill=white,text=ink,inner sep=1pt] {$3/4$};
  \draw[ink,line width=.45pt] ($(S)+(150:.20)$) arc (150:180:.20);
  \node[inner sep=1pt] at ($(S)+(165:.37)$) {$30^\circ$};

  \foreach \p in {A,B,S,T,Q,U,L} \node[dot] at (\p) {};
  \node[above] at (U) {$U$};
  \node[below] at (L) {$L$};
  \node[above left] at (A) {$A$};
  \node[below left] at (B) {$B$};
  \node[above right] at (S) {$S$};
  \node[below right] at (T) {$T$};
  \node[right] at (Q) {$Q$};
\end{tikzpicture}

%% file: chapters/06-remark.tex
\section*{AI Usage}
We used ChatGPT (GPT-5-family models and later GPT-6) and Codex to develop and present this proof. Building on the authors’ ideas concerning supercritical triangles (Definition~\ref{def-deficit}), area loss (Equation~\ref{eq-area-budget}), and enclosing triangles for finite point sets (Lemma~\ref{lem-support-sum}), we developed a computer-assisted proof of approximately 100 pages through discussions with ChatGPT. Separately, following our proposed strategy of first establishing that a hypothetical cover contains exactly one supercritical triangle (Proposition~\ref{prop-minimum}), Codex produced a second proof of comparable length. At our request, Codex combined ideas from the two proofs into an argument of approximately 16 pages. This draft introduced the comparison between inner and outer chains (Lemma~\ref{lem-chain}) and the use of the smaller concentric hexagon $\mu H$.

We subsequently made extensive use of ChatGPT and Codex to simplify the proof and improve its exposition. The authors reviewed and revised the arguments and take full responsibility for the paper.

\section*{Remark}
\phantomsection\addcontentsline{toc}{section}{Remark}
On 24 September 2026, we became aware of Kuznetsov's computer-assisted
proof of the $n=3$ case of the Conway--Soifer conjecture, formalized in
Lean~\cite{Kuznetsov2026}, which implies the main Theorem~\ref{thm:main}. Our proof was obtained independently of that
work. The present paper gives a geometric argument that can be read and
checked directly from the manuscript, without relying on computer-generated
certificates or computer-assisted verification.

%% file: chapters/07-acknowledgements.tex
\section*{Acknowledgements}
\phantomsection\addcontentsline{toc}{section}{Acknowledgements}
This work began in March 2025 during the second author's research internship at
Yonsei University under the supervision of Joonkyung Lee, whom he thanks for his
guidance. He also thanks his friend Dongryung Yi for helpful conversations.